\documentclass[10pt]{amsart}
 \usepackage{tikz}
 \usetikzlibrary{decorations.markings}
\usepackage{caption}
 \usepackage[T1,T2A]{fontenc}
\usepackage[russian,english]{babel}
\usepackage{amsmath,amsfonts,amssymb,epsf, euscript,mathtext}
 \usepackage{amsxtra,mathrsfs,textcomp,scalerel}
 \usepackage{amsthm,euscript, bm,graphicx} 
\usepackage[scr=boondox]            
{mathalpha}
  
\usepackage{slashed}
\usepackage{pgf,tikz-cd}
\theoremstyle{plain}
\numberwithin{equation}{section}
\newtheorem{theorem}{Theorem}
\newtheorem{lemma}{Lemma}[section]
\newtheorem{proposition}{Proposition}
\newtheorem{Corollary}{Corollary}
\theoremstyle{definition}
\newtheorem{definition}{Definition}
\newtheorem{example}{Example}
\newtheorem{remark}{Remark}

\makeatletter
\def\@settitle{\begin{center}%
  \baselineskip14\p@\relax
    \bfseries
  \@title
  \end{center}%
  }
\makeatother
\makeatletter
\def\maketitle{\par
  \@topnum\z@ 
  \@setcopyright
  \thispagestyle{firstpage}
    \ifx\@empty\shortauthors \let\shortauthors\shorttitle
  \else \andify\shortauthors
  \fi
  \@maketitle@hook
  \begingroup
  \@maketitle
  \toks@\@xp{\shortauthors}\@temptokena\@xp{\shorttitle}%
  \toks4{\def\\{ \ignorespaces}}
  \edef\@tempa{%
    \@nx\markboth{\the\toks4
      \@nx\MakeUppercase{\the\toks@}}{\the\@temptokena}}%
  \@tempa
  \endgroup
  \c@footnote\z@
  \def\do##1{\let##1\relax}%
  \do\maketitle \do\@maketitle \do\title \do\@xtitle \do\@title
  \do\author \do\@xauthor \do\address \do\@xaddress
  \do\email \do\@xemail \do\curraddr \do\@xcurraddr
  \do\commby \do\@commby
  \do\dedicatory \do\@dedicatory \do\thanks \do\thankses
  \do\keywords \do\@keywords \do\subjclass \do\@subjclass
}
\makeatother
\newcommand{\field}[1]{\ensuremath{\mathbb{#1}}}
\newcommand{\CC}{\field{C}}

\newcommand{\HH}{\field{H}}
\newcommand{\PP}{\field{P}}
\newcommand{\RR}{\field{R}}

\newcommand{\ZZ}{\field{Z}}

\DeclareMathOperator{\im}{Im}
\DeclareMathOperator{\SL}{SL} \DeclareMathOperator{\PSL}{PSL}
 \DeclareMathOperator{\re}{Re}

\newcommand{\del}{\partial}
\newcommand{\delb}{\bar\partial}

\newcommand{\dd}{\mathrm{d}}

\newcommand{\vp}{\varphi}

\newcommand{\K}{\mathcal{K}}

\newcommand{\beeq}{\begin{equation}}
\newcommand{\eenq}{\end{equation}}
\newcommand{\B}{\mathcal{B}}

\newcommand{\R}{{\mathcal{R}}}

\newcommand{\curly}[1]{\mathscr{#1}}
\newcommand{\cA}{\curly{A}}
\newcommand{\cB}{\curly{B}}
\newcommand{\cC}{\curly{C}}

\newcommand{\cE}{\curly{E}}

\newcommand{\cG}{\curly{G}}
\newcommand{\cH}{\curly{H}}

\newcommand{\cL}{\curly{L}}

\newcommand{\cP}{\curly{P}}

\newcommand{\cT}{\curly{T}}

\newcommand{\cX}{\curly{X}}

\newcommand{\al}{\alpha}

\newcommand{\si}{\sigma}
\newcommand{\s}{\gamma}

\newcommand{\bk}{\backslash}
\newcommand{\Ga}{\Gamma}

\newcommand{\pa}{\partial}
\newcommand{\la}{\langle}
\newcommand{\ra}{\rangle}

\newcommand{\vep}{\varepsilon}

\newcommand{\z}{\bar{z}}

\newcommand{\M}{\mathcal{M}}

\newcommand{\g}{\mathfrak{g}}

\makeatletter
\def\blfootnote{\xdef\@thefnmark{}\@footnotetext}
\makeatother

\DeclareMathOperator{\tr}{tr} \DeclareMathOperator{\Hom}{Hom}
 
\DeclareMathOperator{\Aut}{Aut}
 
 \DeclareMathOperator{\End}{End}
\DeclareMathOperator{\Res}{Res} \DeclareMathOperator{\Ad}{Ad}

\usepackage{hyperref}
\hypersetup{colorlinks,citecolor=blue}
\begin{document}
\title{Analytic geometry of moduli of curves and bundles}
\author{L.A. Takhtajan}
\begin{abstract}
This survey addresses various topics in the complex, symplectic, spectral, and algebraic geometry of moduli spaces of algebraic curves and of stable vector bundles over a curve. These spaces are introduced both by using the Kodaira-Spencer deformation theory of complex structures and by interpreting the moduli of curves as the space of solutions to two-dimensional gravity, and the moduli of bundles as the space of solutions to two-dimensional gauge theory. 
The connection between these approaches is provided by the theorem on the Fuchsian uniformization of Riemann surfaces and the Narasimhan\-–Seshadri theorem for stable vector bundles. The complex structure of these spaces, the Weil-Petersson and Narasimhan-Atiyah-Bott Kähler metrics, and their connection to the symplectic geometry of character varieties are described. Projective structures on curves—specifically Fuchsian and quasi-Fuchs\-ian projective connections, as well as Schottky projective connections—are introduced, and results regarding the relationship between the Liouville action, the accessory parameters of the Fuchsian uniformization, and the Weil-Petersson metric are presented, which admit an interpretation in terms of reciprocity laws. The survey also describes   
three natural K\"{a}hler metrics on the moduli space of orbifolds and presents two definitions for them: one based on integral formulas involving special values of
the resolvent kernel of the Laplace operator, and the other—an algebraic-geometric definition—using the Deligne pairing. It explains how these metrics are used in local index theorems of Quillen type for families of $\bar{\partial}$-operators, and outlines their role in the Deligne–Riemann–Roch metric isomorphism for line bundles over moduli spaces of curves.
\end{abstract}
\maketitle
\tableofcontents
\section{Introduction}
This survey is based on the I.~R.~Shafarevich Memorial Lectures delivered at the Steklov Mathematical Institute on June 3–6, 2024. It presents a collage of interconnected results from complex, symplectic, spectral, and algebraic geometry of the moduli spaces of algebraic curves and vector bundles. The choice of topics and their interconnections illustrate the unity of mathematics and theoretical physics, reflecting the author’s own tastes and interests. The survey is intended for a broad audience, ranging from beginning mathematicians to specialists in algebraic geometry and theoretical physicists.

The uniformization of algebraic curves and their moduli spaces is discussed in the final chapter of the classic monograph by I.~R.~Shafarevich \cite{Shafarevich-book} and in the survey by A.~N.~Tyurin \cite{Tyurin}; it was through these works that the author was introduced to the subject. These texts have profoundly influenced the content and expository style of the present survey.

Let us outline its content in greater detail. In Section \ref{moduli}, we recall the definitions and basic properties of moduli spaces of algebraic curves and vector bundles. Specifically, Section \ref{moduli-vb} presents two equivalent descriptions of the moduli space of stable vector bundles of degree $d$ and rank $n$ over an algebraic curve of genus $g>1$: one as the set of equivalence classes of Cauchy-Riemann operators, and the other as the set of classical solutions to a two-dimensional gauge theory. This space is a complex manifold of complex dimension $n^2(g-1)+1$; it is compact when $n$ and $d$ are coprime. The moduli space carries a natural K\"{a}hler metric, introduced in the works of M.~S.~Narasimhan and of M.~Atiyah and R.~Bott. Section \ref{moduli-vb} also presents the famous Narasimhan-Seshadri theorem, which shows that the moduli space, viewed as a real manifold, is naturally isomorphic to the so-called character variety—the space of representations (up to conjugation) of the surface's fundamental group into the unitary group $G=\mathrm{U}(n)$. Furthermore, the Narasimhan-Atiyah-Bott symplectic form coincides with the symplectic form introduced by W.~Goldman.

Section \ref{moduli-curves} describes the moduli space of algebraic curves of genus $g > 1$—compact Riemann surfaces—and the associated Teichm\"{u}ller space. We present two equivalent approaches: one in terms of classical solutions to two-dimensional gravity (with a cosmological constant), and the other in terms of the Kodaira-Spencer theory of deformations of complex structures. The first approach relies on the Picard-Poincar\'{e} theorem on the existence of metrics with constant negative Gaussian curvature on a compact topological surface of genus $g > 1$, while the second is significantly simplified by the use of the Fuchsian uniformization theorem and the theory of the Beltrami equation developed by Ahlfors, Bers, and Boyarski. This section also describes the natural K\"{a}hler metric on Teichm\"{u}ller space and the moduli space—the Weil-Petersson metric introduced by A.~Weil. Finally, Section \ref{moduli-curves} considers the Teichm\"{u}ller space for the general case of orbifolds—Riemann surfaces with a finite number of marked points that have prescribed multiplicities.

Section \ref{projective} is directly related to the survey by A.~N.~Tyurin \cite{Tyurin} and can be viewed as its natural continuation. Specifically, Section \ref{proj3.1} introduces affine and projective structures on curves, while Section \ref{proj3.2} provides a detailed description of projective structures on curves of genus $g>1$, Fuchsian and quasi-Fuchsian projective connections, as well as Schottky projective connections. Section \ref{proj3.3} is based primarily on the work of P.~G.~Zograf and the author; it presents results concerning the relationship between the so-called Liouville action, the accessory parameters of Fuchsian uniformization, and the Weil-Petersson metric—results that admit an interpretation in terms of reciprocity laws. Section \ref{proj3.4} is devoted to generalizing these laws to the case of quasi-Fuchsian and Kleinian projective connections and is based on the work of C.~McMullen \cite{McM} as well as on the joint work by Lee-Peng Teo and the author \cite{Teo-LT}.

In Section \ref{kahler}, we describe three natural K\"{a}hler metrics on the moduli space of orbifolds: the Weil-Petersson metric and the so-called cusp and elliptic metrics introduced in the works of P.~G.~Zograf and the author \cite{TZ-88, TZ-91, TZ-17}. Specifically, in Section \ref{3-metrics}, these metrics are defined analytically by using integral formulas involving special values of the 
resolvent kernel of the Laplace operator, while Section \ref{three-metrics-ag} presents an algebraic-geometric description using the Deligne pairing.

Section \ref{Q-Deligne} is devoted to local index theorems in the Quillen form for families of $\bar{\partial}$-operators and to the Deligne metric isomorphism for line bundles over moduli spaces of curves. While intended for a more prepared and sophisticated reader, it can also serve as an introduction to the subject.

Specifically, we begin by recalling the statement of the Grothendieck-Riemann-Roch theorem and its connection to the Atiyah-Singer index theorem for families of $\bar{\partial}$-operators. In Section \ref{local-Q}, we present a fundamental result by D. Quillen \cite{Quillen}—Theorem \ref{Q-Thm}—concerning the calculation of the first Chern form of the Quillen metric on the determinant bundle over the affine space of Cauchy-Riemann operators on a vector bundle over a fixed Riemann surface. Next, based on the work of P.G. Zograf and the author \cite{ZT-00,TZ-88,TZ-91,TZ-17}, we outline the local index theorem in Quillen's form for a family of $\bar{\partial}$-operators on Riemann surfaces; in Theorem \ref{TZ-index-general}, we state this theorem for the general case of orbifolds—curves with marked points and multiplicities. In the final section, Section \ref{Del-ISO}, we briefly recall Deligne's metric isomorphism \cite{Deligne}, which transforms the Grothendieck-Riemann-Roch formula into an isomorphism of Hermitian bundles, thereby refining the canonical isomorphism for families of algebraic curves. We then explain how it can be derived from the local index theorem for a family of $\bar{\partial}$-operators on curves. This subject matter falls within the scope of Arakelov geometry and is related to the works \cite{F1,FIM,Weng}.

\section{Moduli spaces}\label{moduli}

Here we recall the definitions and basic properties of the moduli spaces of smooth, irreducible algebraic curves over the field of complex numbers $\mathbb{C}$(compact Riemann surfaces) and of holomorphic vector bundles over them. As we shall see, the moduli space of curves represents the space of solutions to two-dimensional gravity, whereas the moduli space of bundles represents the space of solutions to two-dimensional gauge theory. Since gauge theories are simpler, we begin with bundles.

\subsection{Moduli of bundles} \label{moduli-vb}
Let $E$ be a complex vector bundle of rank $n$ and degree $d$ over a compact Riemann surface $X$ of genus $g \geq 1$.
Let $\dd = \partial + \bar{\partial}$ denote the de Rham exterior derivative operator on $X$, and let
$\Omega^{p,q}(X,E)$ denote the space of $(p,q)$-forms on $X$ with values in the bundle $E$, 
where $p+q \leq 2$. A complex structure on $E$ is introduced by a Cauchy-Riemann operator.
\begin{definition}  
A Cauchy-Riemann operator on a bundle $E$ is a $\mathbb{C}$-linear map
$$D: \Omega^{0}(X, E)\to\Omega^{0,1}(X,E)$$
such that
$$D(f s)=(\bar{\partial} f)\otimes s + f Ds\quad\text{for all}\quad f\in\Omega^{0}(X)\;\;\text{and}\;\;s\in\Omega^{0}(X,E).$$
\end{definition}
In terms of the open covering $\mathcal{U}=\{U_{\alpha}\}_{\alpha\in A}$ of the surface  
$X$ and transition functions $g_{\al\beta}: U_{\al}\cap U_{\beta}\to\mathrm{GL}(n,\CC)$ of the bundle $E$, the operator $D$ on $\Omega^{0}(U_{\al},\CC^{n})$ has the form
\begin{equation}\label{D-B}
D s_{\al}=(\delb+B_{\al})s_{\al}.
\end{equation}
Here,  $s_{\al}: U_{\al}\to\CC^{n}$ are sections of the bundle  $E$ such that  $s_{\al}=g_{\al\beta}s_{\beta}$ on $U_{\al}\cap U_{\beta}$, and $B_{\al}\in\Omega^{0,1}(U_{\al},\End\CC^{n})$ is a collection of $(0,1)$-forms satisfying the relations
\begin{equation}\label{CR-transform}
B_{\al}=g_{\al\beta}B_{\beta}g_{\al\beta}^{-1} -\delb g_{\al\beta}\cdot g_{\al\beta}^{-1}\quad\text{on}\quad U_{\al}\cap U_{\beta}.
\end{equation}

Let $\cC$ denote the space of Cauchy-Riemann operators on the bundle  $E$. This is an infinite-dimensional affine space  over the complex vector space $\Omega^{0,1}(X,\End E)$, where $\End E$ is the bundle of the endomorphisms of $E$.

Denote the operators \eqref{D-B} by  $\delb_{B}=\delb+B$. Since $\dim X=1$, we have $\delb_{B}^{\,2}=0$, so $\delb_{B}$ defines a complex structure on the bundle $E$. Specifically,  there exists an open covering $\mathcal{U}$ of the surface $X$, such that for each
$U_{\al}$, the equation
\begin{equation}\label{delb-s}
\delb f_{\al} = - B_{\al}f_{\al}
\end{equation}
has a solution $f_{\al}:U_{\al}\to\mathrm{GL}(n,\CC)$  (see \cite{AB, Kob, Mal}). 
Then, from \eqref{CR-transform}  we find that the transition functions
\begin{equation}\label{hol-t-fun}
h_{\al\beta}=f_{\al}^{-1}g_{\al\beta}f_{\beta}
\end{equation}
are holomorphic and define a complex structure on the bundle $E$.  We denote the holomorphic vector bundle $(E,\delb_{B})$ obtained in this manner by $\bm{E}$.

Conversely, suppose that in a bundle $E$ over a compact Riemann surface $X$ we are given a complex structure, defined by holomorphic transition functions $h_{\al\beta}$. Since smooth complex bundles over $X$ of a fixed rank and degree are equivalent, there exist smooth functions $f_{\al}:U_{\al}\to\mathrm{GL}(n,\CC)$ satisfying the relation (2.4). Then, this complex structure corresponds to the Cauchy-Riemann operator $\delb+B$, where $B_{\al}=-\delb f_{\al} f^{-1}_{\al}$. 

\begin{remark} Solutions to equation (2.3) differ by right-multiplication by a holomorphic function $h_{\al}:  U_{\al}\to\mathrm{GL}(n,\CC)$, so the transition functions $h_{\al}^{-1}h_{\al\beta}h_{\beta}$  define the same bundle $(E,\delb_{B})$.
\end{remark}

Using terminology standard in gauge theories, we call the automorphism group of the bundle $E$, denoted by $\mathrm{Aut}(E)$, the \emph{complexified gauge group} and denote it by $\mathcal{G}^{\mathbb{C}}$. It is an infinite-dimensional complex Lie group with elements $g=\{g_{\alpha}: U_{\alpha}\to\mathrm{GL}(n,\mathbb{C})\}$, where
$$g_{\alpha}=\mathrm{Ad}\,g_{\alpha\beta}\cdot g_{\beta}\quad\text{on}\quad U_{\alpha}\cap U_{\beta}.$$
The group $\mathcal{G}^{\mathbb{C}}$ acts on $\cC$ by complexified gauge transformations
$$g\cdot\bar{\partial}_{B}=g\circ\bar{\partial}_{B}\circ g^{-1}=\bar{\partial}+B^{g},$$
where
\begin{equation}\label{B-g}
B^{g}=gBg^{-1}-\bar{\partial} g g^{-1},\quad g\in \mathcal{G}^{\mathbb{C}}.
\end{equation}

The following statement is easily proved. 
\begin{lemma} The holomorphic bundles $(E,\delb_{B})$ и $(E,\delb_{B'})$ are equivalent if and only if there exists $g\in \mathcal{G}^{\CC}$ such that  $\delb_{B'}=g\cdot\delb_{B}$.
\end{lemma}
Therefore, it seems natural to define the moduli space of holomorphic vector bundles of rank $n$ and degree $d$ as the quotient space
$$\mathcal{M}=\cC/\mathcal{G}^{\CC}.$$
However, the complex-analytic $\mathcal{M}$ space is highly singular. Let us explain this in more detail.

First, it is easy to show that the formal (Zariski) holomorphic tangent space $T_{\bm{E}}\mathcal{M}$ at a point on $\mathcal{M}$ corresponding to the equivalence class of the bundle $\bm{E}$ coincides with the Dolbeault cohomology group $H_{\bar{\partial}}^{0,1}(X,\End \bm{E})$ with coefficients in the bundle $\End\bm{E}$. Indeed, the Lie algebra of the complex group $\mathcal{G}^{\mathbb{C}}$ is the vector space $\Omega^{0}(X,\End E)$, and it follows from \eqref{B-g} that the tangent space to the orbit $\mathcal{O}_{B}=\{B^{g}: g\in\mathcal{G}^{\mathbb{C}}\}$ is the image of $\Omega^{0}(X,\End E)$ under the map $\bar{\partial}_{B}: \Omega^{0}(X,\End E)\to\Omega^{0,1}(X,\End E)$. Recalling that $\bar{\partial}_{B}$ is the complex structure operator on the holomorphic bundle $\bm{E}$, we have
\begin{equation}\label{T-E-M}
T_{\bm{E}}\mathcal{M}=H_{\bar{\partial}}^{0,1}(X,\End \bm{E}).
\end{equation}
Thus, by the Dolbeault theorem, we obtain an isomorphism
$$T_{\bm{E}}\mathcal{M}\simeq H^{1}(X,\End \bm{E})$$
between the tangent space and the cohomology group of the sheaf of holomorphic sections of the bundle $\End \bm{E}$. This is consistent with the Kodaira-Spencer theory of deformations of complex structures, where this identification corresponds to the local variation map (see \cite{NS2} and the references therein).

Secondly, from the Riemann-Roch theorem for vector bundles, we have
$$\dim H^{0}(X,\End \bm{E}) -\dim H^{1}(X,\End \bm{E})=n^{2}(1-g),$$
so the dimension of the formal tangent space to $\mathcal{M}$ depends on the point in $\mathcal{M}$ and is minimal when $H^{0}(X,\End \bm{E})=\CC$. Bundles $\bm{E}$ satisfying this condition are called simple;
they correspond to smooth points of the space $\mathcal{M}$. Specifically, Narasimhan and Seshadri showed \cite{NS2} that the moduli space $\mathcal{S}(n,d)$ of simple bundles of rank $n$ and degree $d$ is a connected complex manifold of dimension
$n^{2}(g-1)+1$. However, this space is not Hausdorff!

Finally, a complex manifold that is Hausdorff in the classical topology arises when considering stable bundles.
\begin{definition}[Mumford] A holomorphic vector bundle $E$ of rank $n$ and degree $d$ over a curve $X$ is called stable if, for any proper holomorphic subbundle $F \subset E$, the inequality
$$\mu(F) < \mu(E)$$
holds, where $\mu(E) = d/n$ is the slope of the bundle $E$, and $\mu(F) = \deg F / \text{rank}\, F$ is the slope of the bundle $F$.
\end{definition}

Mumford \cite{M} showed that the set of equivalence classes of stable bundles of rank $n$ and degree $d$ forms a nonsingular quasi-projective algebraic variety $\mathcal{M}(n,d)$ of dimension $n^2(g-1)+1$, which is Hausdorff in the classical topology. In other words,
$$\mathcal{M}(n,d)=\cC^{s}/\mathcal{G}^{\mathbb{C}},$$
where $\cC^{s}$ is the set of Cauchy-Riemann operators for which the corresponding holomorphic bundles are stable. Narasimhan and Seshadri \cite{NS2} gave an explicit description of the variety $\mathcal{M}(n,d)$ in terms of representations of the fundamental group of the Riemann surface $X$, which we discuss below.

Let us now consider the gauge theory approach originating from Atiyah and Bott \cite{AB}. Choose a Hermitian metric $h$ on the bundle $E$ and consider the affine space $\mathcal{A}$ of unitary connections $d_A = \partial + A$ on $E$. The unitarity condition implies that the $(1,0)$-component $A^{1,0}$ in the decomposition $A = A^{1,0} + A^{0,1}$ is determined by the $(0,1)$-component $A^{0,1} = B$. Specifically,
$$A^{1,0}_{\alpha} = h^{-1}_{\alpha} \partial h_{\alpha} + h^{-1}_{\alpha} B_{\alpha}^* h_{\alpha},$$
where $*$ denotes the Hermitian adjoint in $\text{End}(\mathbb{C}^n)$. From the transformation law
$$g_{\alpha\beta}^* h_{\alpha} g_{\alpha\beta} = h_{\beta} \quad \text{on} \quad U_{\alpha} \cap U_{\beta}$$
and formula \eqref{CR-transform}, we obtain
\begin{equation}\label{A-transform}
A_{\alpha} = g_{\alpha\beta} A_{\beta} g_{\alpha\beta}^{-1} - \partial g_{\alpha\beta} \cdot g_{\alpha\beta}^{-1} \quad \text{on} \quad U_{\alpha} \cap U_{\beta}.
\end{equation}
Thus, we have an isomorphism
$$\mathcal{A} \simeq \cC.$$

The gauge group $\mathcal{G}$—the subgroup of unitary automorphisms of the Hermitian bundle $E$ defined by $\mathcal{G}=\{g\in\Aut(E): g\cdot h=h\}$—acts on the affine space $\mathcal{A}$ of unitary connections.
This action is given by the gauge transformations
\begin{equation}\label{cal-unitary}
A\mapsto A^{g}=gAg^{-1}-\dd g g^{-1},
\end{equation}
where the complex Lie group $\mathcal{G}^{\CC}$ is the complexification of the Lie group $\mathcal{G}$.

As usual, denote by $F_{A}$ the curvature form of the connection $d_{A}$:
$$F_{A}= dA+A\wedge A \in \Omega^{2}(X,\End E).$$ 
It follows from the transformation law \eqref{cal-unitary} that the gauge group acts on the curvature form by conjugation:
$$F_{A}\mapsto F_{A^{g}}=gF_{A}g^{-1}.$$

Next, choose a Hermitian metric of unit area on $X$ and consider the Hodge duality operator (Hodge star)
$\star: \Omega^{2}(X,\End E)\to \Omega^{0}(X,\End E)$,
constructed using the metrics on the bundle $E$ and on the curve $X$.
\begin{definition}
A connection $d_{A}$ on a Hermitian bundle $E$ has constant central curvature if
$$\star\, F_{A}=-2\pi\sqrt{-1}\,\mu(E)I,$$
where $I$ is the identity automorphism of the bundle $E$ and $\mu(E)$ is the slope of the bundle.
\end{definition}

Denote by $\cA_{0}$ the space of irreducible unitary connections on the bundle $E$ with constant central curvature. 
The following result is the famous Narasimhan–Seshadri theorem \cite{NS2}, as formulated by Donaldson \cite{D}. 
\begin{theorem} \label{Don} The action of the gauge group $\mathcal{G}$ on $\cA_{0}$ is free, and there is an isomorphism
$$\cC^{s}/\mathcal{G}^{\CC}\simeq\cA_{0}/\mathcal{G}.$$
\end{theorem}
The proof in \cite{D} employs the functional
$$\Phi(A)=\int_{X}\Vert \star F_{A}+2\pi\sqrt{-1}\mu(E)I\Vert^{2},$$
where
$$\Vert\omega\Vert^{2}=\tr(\omega\wedge \star\, \omega),\quad\omega\in\Omega^{p,q}(X,\End E),$$
and Uhlenbeck's theorem on the weak compactness of uniformly bounded sequences of $L^{2}$-connections.

The critical points of the functional $\Phi(A)$ are connections $d_A \in \mathcal{A}_0$ with constant central curvature. As explained by Atiyah and Bott \cite{AB}, $\Phi(A)$ is a perfect equivariant Morse function on the space $\mathcal{A}$.

Let us now state the precise formulation of the Narasimhan-Seshadri theorem and its connection to Donaldson's theorem. Specifically, let $n \geq 2$; choose $x_0 \in X$ and turn the Riemann surface $X$ into an orbifold $X^*$, where $x_0$ is the unique point with a nontrivial stabilizer $\mathbb{Z}/n\mathbb{Z}$. Let $\pi_1^* = \pi_1(X^*, x_0)$ be the fundamental group of the orbifold $X^*$; this is a central extension of the fundamental group $\pi_1 = \pi_1(X, x_0)$ of the Riemann surface $X$ by an element $c$ of order $n$.
\begin{definition} Let $d$ be an integer. A representation $\rho: \pi_1^* \to \mathrm{U}(n)$ is called admissible if, for the generator $c$ of order $n$, we have
$$\rho(c)=e^{\frac{2\pi\sqrt{-1}d}{n}}I.$$
\end{definition}
When $d=0$, an admissible representation becomes a unitary representation of the fundamental group $\pi_{1}$.

According to the uniformization theorem (see the general formulation in the next section),
$$X^{*}\simeq \Gamma\backslash\mathbb{H},$$
where
$$\mathbb{H}=\{z=x+\sqrt{-1}\,y \in\mathbb{C}: y>0\}$$
is the Lobachevsky plane, and $\Gamma$ is a Fuchsian group with an elliptic generator of order $n$. As an abstract group, $\Gamma\simeq\pi^{*}_{1}$.
Therefore, for each admissible representation $\rho: \pi^{*}_{1}\to\mathrm{U}(n)$ there is an associated holomorphic vector bundle $E_{\rho}$ of rank $n$ and degree $d$ over $X$, whose structure sheaf
consists of $\Gamma$-invariant sections of the direct image of the structure sheaf of the trivial bundle $\mathbb{H}\times\mathbb{C}^{n}\to\mathbb{H}$ under the branched covering $\mathbb{H}\to X$ (branched at the point $x_{0}$) with transformation group $\Gamma$. This is the well-known Grothendieck construction; see, for example, the exposition in \cite{NS2}. For $d=0$, the bundle $E_{\rho}$ is simply the quotient of the bundle $\HH\times\CC^{n}\to\HH$ by the free action of $\pi_{1}$.

The following fundamental result holds  \cite{NS2}.
\begin{theorem}[Narasimhan-Seshadri] \label{NS} A bundle $E$ of rank $n$ and degree $d$ over $X$ is stable if and only if $E \simeq E_{\rho}$, where $\rho$ is an irreducible unitary representation of $\pi_1$.
Moreover, $E_{\rho_1} \simeq E_{\rho_2}$ if and only if the irreducible unitary representations $\rho_1$ and $\rho_2$ are equivalent.
\end{theorem}
Furthermore, the proof in \cite{NS2} shows that $\mathcal{M}(n,d)$ has the natural structure of a complex manifold that is Hausdorff in the classical topology,
and that $\mathcal{M}(n,d)$ is compact if $n$ and $d$ are coprime.
\begin{remark} In the case $n=1$, the Narasimhan-Seshadri theorem reduces to the classical isomorphism
$$\text{Pic}^{0}(X) \simeq \text{Hom}(\pi_{1}, \mathrm{U}(1)),$$
where $\text{Pic}^{0}(X)$ is the Picard group of equivalence classes of line bundles of degree $0$ on $X$.
\end{remark}

From the Narasimhan-Seshadri theorem, it follows immediately that the standard metric on $\mathbb{C}^n$ induces a Hermitian metric on the stable bundle $E=E_\rho$ (which is degenerate if $d \neq 0$).
Using the Green's function of the Laplacian associated with a Hermitian (conformal) metric on $X$, one can easily construct a smooth metric on the bundle $E$ such that the corresponding canonical connection
has constant central curvature (see \cite{TZ}). Thus, Theorem \ref{Don} follows from Theorem \ref{NS}. Conversely, it is easy to verify that any connection with constant
central curvature determines an admissible representation of the central extension of the fundamental group $\pi_1$. This demonstrates the equivalence of the Narasimhan-Seshadri and Donaldson formulations.

For a stable bundle $E$, the endomorphism bundle $\End E$ has degree $0$ and is constructed as the quotient of the trivial bundle $\mathbb{H} \times \End \mathbb{C}^n \to \mathbb{H}$ by the adjoint action $\mathrm{Ad}\,\rho$ of the fundamental group $\pi_1$ on $\End \mathbb{C}^n$, where $\rho$ is an irreducible admissible representation such that $E \simeq E_\rho$. Because the Hermitian metric on $\End E$ induced by the metric on $E$ is regular, it follows from  \eqref{T-E-M} and the Hodge theorem for bundles, that
\begin{equation}\label{T-Hodge}
T_{E}\mathcal{M}(n,d)\simeq\cH^{0,1}(X,\End E).
\end{equation}
Here, $\cH^{0,1}(X,\End E)$ denotes the space of harmonic (in this case, anti-holomorphic) $(0,1)$-forms on $X$ with values in $\End E$.

On $\mathcal{M}(n,d)$, there is a natural K\"{a}hler metric, introduced independently by Narasimhan \cite{Narasimhan} and by Atiyah and Bott \cite{AB}. Specifically,
using the isomorphism \eqref{T-Hodge}, we define
$$\la\mu_{1},\mu_{2}\ra_{NAB}=\int_{X}\tr(\mu_{1}\wedge\star\mu_{2}),\quad\text{where}\quad \mu_{1},\mu_{2}\in T_{E}\mathcal{M}(n,d).$$
A proof that the Narasimhan–Atiyah–Bott metric is K\"{a}hler can be found in \cite{Narasimhan, AB, TZ}, and we denote its symplectic form by $\omega_{NAB}$. As we shall see below,
this metric is a natural analogue of the Weil–Petersson metric on the moduli space of curves.

The Narasimhan–Seshadri theorem allows one to identify the moduli space with the so-called character variety of the group $\pi^{*}_{1}$ 
with the values in the Lie group $G=\text{U}(n)$, defined as follows.
\begin{definition}
The character variety $\K_{G}$ of the group $\pi^{*}_{1}$ with values in the Lie group $G=\mathrm{U}(n)$ is the quotient space
$$\K_{G}=\Hom_{0}(\pi^{*}_{1}, G)/G$$
of the set $\Hom_{0}(\pi^{*}_{1}, G)$ of irreducible, admissible representations of the group $\pi^{*}_{1}$ by the adjoint action of the group $G$.
\end{definition}

As shown in \cite{Goldman-1}, the character variety $\K_{G}$ is a real-analytic manifold. The tangent space to $\K_{G}$ at a point corresponding to the 
equivalence class of a representation $\rho$ is the group cohomology space $H^{1}(\pi_{1},\g_{\Ad\rho})$ of the fundamental group $\pi_{1}$ with values in the $\pi_{1}$-module  
$\g_{\Ad\rho}$, 
where $\g=\frak{u}(n)$ 
is the Lie algebra of the group $G$. The character variety $\K_{G}$ carries a natural 
symplectic form—the so-called Goldman form \cite{Goldman-1}—defined as
$$\omega_{G}(\chi_{1},\chi_{2})=\la\chi_{1}\cup\chi_{2}\ra([X]), \quad\text{where}\quad \chi_{1},\chi_{2}\in H^{1}(\pi_{1},\g_{\Ad\rho}).$$
Here, $[X]\in H_{2}(X,\ZZ)$ is the fundamental cycle of the surface $X$, and $\la~,~\ra$ is the Killing form on the Lie algebra $\frak{g}$.

From the Narasimhan-Seshadri theorem, we immediately obtain
\begin{Corollary} \label{Cor-1} There exists an isomorphism of real-analytic manifolds
$$\mathcal{M}(n,d)\simeq \K_{G}.$$
\end{Corollary}
Thus,
\begin{equation}\label{M-K}
T_{E}\mathcal{M}(n,d)\simeq H^{1}(\pi_{1},\g_{\Ad\rho}),
\end{equation}
where $T_{E}\mathcal{M}(n,d)$ is viewed as a real vector space. Therefore, although the complex structure of the moduli space $\mathcal{M}(n,d)$ depends on the complex structure of $X$,
as a real-analytic manifold, $\mathcal{M}(n,d)$ is determined solely by the topology of the surface $X$.

The isomorphism \eqref{M-K} is described explicitly using a period mapping.
It is easy to verify that for $\mu\in\cH^{0,1}(X,\End E)$ we have
$$\vp(\gamma)=\int_{\gamma}(\mu-\sqrt{-1}\star\mu),\quad\text{for}\quad\gamma\in\pi_{1},$$
where $\vp\in Z^{1}(\pi_{1},\g_{\Ad\rho})$ is the Eichler cocycle corresponding to the anti-holomorphic $(0,1)$-form $\mu$.

Using the isomorphism \eqref{M-K}, the Goldman form $\omega_{G}$ pulls back to $\mathcal{M}(n,d)$.
It turns out that this form coincides with the Narasimhan–Atiyah–Bott symplectic form $\omega_{NAB}$. Thus, although the Narasimhan–Atiyah–Bott metric depends on the complex structure of the Riemann surface $X$, its symplectic form depends only on the topology of $X$ and is described explicitly in algebraic-topological terms. A simple proof of this statement employs R. Fox's free differential calculus and an explicit expression for the fundamental class $[X]$ in terms of group homology $H_{2}(\pi_{1},\ZZ)$ (see \cite{LT-1} and the references therein).

\subsection{Moduli of curves} \label{moduli-curves}

Let $S$ be a fixed compact oriented smooth surface of genus $g \geq 1$, and let $\cG$ be the group of orientation-preserving diffeomorphisms of $S$.
A complex-analytic atlas on $S$ is an open covering $\mathcal{U}=\{U_{\alpha}\}_{\alpha\in A}$ of the surface $S$ with coordinate maps $z_{\alpha}:U_{\alpha}\to \mathbb{C}$ and holomorphic transition functions
\begin{equation}\label{g-a-b}
g_{\alpha\beta}=z_{\alpha}\circ z_{\beta}^{-1}: z_{\beta}(U_{\alpha}\cap U_{\beta})\to z_{\alpha}(U_{\alpha}\cap U_{\beta}).
\end{equation}
A function $f: U\to\mathbb{C}$ defined on an open set $U\subseteq X$ is holomorphic if the functions $f_{\alpha}\circ z_{\alpha}^{-1}$—where $f_{\alpha}$ is the restriction of $f$ to $U\cap U_{\alpha}$—are holomorphic on $z_{\alpha}(U\cap U_{\alpha})$.
By a common abuse of notation, we will often denote the complex coordinate on $z_{\alpha}(U_{\alpha})$ by $z_{\alpha}$ and the functions $(f_{\alpha}\circ z_{\alpha}^{-1})(z_{\alpha})$ by $f(z_{\alpha})$.
Two coordinate coverings with holomorphic transition functions are equivalent if their union is a complex-analytic atlas.
An equivalence class of complex-analytic atlases defines a complex structure on $S$—a Riemann surface $X$.

Consider the set $\cA$ of all complex structures on a surface $S$. The group $\cG$ acts on $\cA$ in a natural way, mapping the atlas $\{(U_{\alpha},z_{\al})\}_{\al\in A}$ to the atlas $\{(h(U_{\alpha}),\zeta_{\al}=z_{\al}\circ h^{-1})\}_{\al\in A}$, where $h\in\cG$. Denote by $X$ and $Y$ the Riemann surfaces corresponding to the first and second atlases, respectively. Then $h: X\to Y$ is a biholomorphic map between them. Although the action of $\cG$ on $\cA$ is not free (a Riemann surface may have a finite automorphism group), the quotient space
$$\mathcal{M}_{g}=\cA/\cG,$$
defined as an orbifold, is the moduli space of Riemann surfaces of fixed genus $g$.

The action of the connected component of the identity of the group $\cG$—the subgroup $\cG_0$ of diffeomorphisms homotopic to the identity—is free, and the corresponding quotient space
$$T_g = \mathcal{A}/\cG_0$$
is the Teichm\"{u}ller space. It is a complex manifold of dimension $3g-3$ for $g>1$ and dimension $1$ for $g=1$ (in this case, $T_1 = \mathbb{H}$). The quotient group $\text{Mod}_g = \cG/\cG_0$ is the Teichm\"{u}ller modular group, also known as the mapping class group of the surface $S$. It acts on $T_g$ discretely but not freely, so that
$$\mathcal{M}_g = T_g/\text{Mod}_g$$
is a complex orbifold of dimension $3g-3$ for $g>1$ (the moduli stack). For $g=1$, we have $\text{Mod}_1 = \text{PSL}(2, \mathbb{Z})$, and $\mathcal{M}_1 = \mathbb{H}/\text{PSL}(2, \mathbb{Z})$ is the modular curve.
 
To add variety to the exposition, let us now describe the moduli space in terms of two-dimensional gravity. Let $\mathscr{M\!e\!t}$ be the Fr\'{e}chet space of all Riemannian metrics on a surface $S$, and let $\mathscr{W\!\!e\!y\!l}$ be the space of conformal factors—smooth, positive functions on $S$. The group $\mathscr{W\!\!e\!y\!l}$ acts on the space of metrics $\mathscr{M\!e\!t}$ by conformal transformations, while the group $\cG$ acts via pullbacks.
 
 From the classical theorem of Gauss regarding the existence of isothermal coordinates on a surface $S$ with a given Riemannian metric, we obtain a map
$\mathscr{M\!e\!t}\to\cA$ that induces an isomorphism
$$\cA\simeq\mathscr{M\!e\!t}/ \mathscr{W\!\!e\!y\!l}.$$
By the Picard-Poincar\'{e} theorem\footnote{In modern terminology, Picard \cite{Picard} proved this statement for compact surfaces, while Poincar\'{e} \cite{Poincare} proved it for punctured orbifolds.}, in the case $g>1$ we obtain the isomorphism
$$\mathscr{M\!e\!t}/ \mathscr{W\!\!e\!y\!l}=\mathscr{M\!e\!t}_{-1},$$
where $\mathscr{M\!e\!t}_{-1}$ is the space of metrics of constant Gaussian curvature $-1$ on the surface $S$. (In the case $g=1$, we obtain the space of flat metrics $\mathscr{M\!e\!t}_{0}$). Thus, for $g>1$, we have
$$\mathcal{M}_{g}=\mathscr{M\!e\!t}_{-1}/\cG\quad\text{and}\quad T_{g}=\mathscr{M\!e\!t}_{-1}/\cG_{0}.$$
The action of the group $\cG_{0}$ on $\mathscr{M\!e\!t}_{-1}$ is free, and the Teichm\"{u}ller space has the natural structure of a complex manifold of dimension $3g-3$.
 
The proof of these statements in [52] uses the machinery of nonlinear functional analysis (such as Sobolev spaces, the Nash-Moser implicit function theorem).

\begin{remark} It is worth noting a fundamental difference between the moduli spaces of bundles and those of curves. Specifically, the gauge group $\mathcal{G}$ acts freely on the space $\mathcal{A}_{0}$ of indecomposable unitary connections on a bundle $E$ with constant central curvature. In contrast, the action of the diffeomorphism group $\cG$ on $\mathscr{M\!e\!t}_{-1}$ has fixed points, and only the action of its connected component $\cG_{0}$ is free. The resulting Teichm\"{u}ller space $T_{g}$ is contractible and serves as the universal cover of the moduli space $\mathcal{M}_{g}$. Obtaining an explicit algebraic or differential-geometric description of the universal cover of the moduli space of bundles $\mathcal{M}(n,d)$ is an interesting problem.
\end{remark}
 
 Let us now describe the complex structure on the space $\mathcal{M}_{g}$ using Kodaira-Spencer theory.
 Fix a complex structure on $S$---a Riemann surface $X$ with a complex-analytic atlas $\{(U_{\alpha},z_{\alpha})\}_{\alpha\in A}$ and transition functions \eqref{g-a-b}---and denote by $\mathcal{B}^{-1,1}(X)=\Omega^{0,1}(X,TX)$ the space of Beltrami coefficients. In other words, $\mu\in\mathcal{B}^{-1,1}(X)$ is a collection of functions $\mu_{\alpha}: z_{\alpha}(U_{\alpha})\to\mathbb{C}$ satisfying the relation
\begin{equation}\label{beltrami-transform}
\mu_{\alpha}\circ g_{\alpha\beta}\frac{\overline{g_{\alpha\beta}'}}{g_{\alpha\beta}'}=\mu_{\beta}\quad\text{on}\quad z_{\beta}(U_{\alpha}\cap U_{\beta}),
\end{equation}
where the prime denotes the derivative of the holomorphic function $g_{\alpha\beta}(z_{\beta})$. Physicists often say that the Beltrami differential $\mu$ is a tensor of type $(-1,1)$ on the Riemann surface $X$; that is, the expression $\mu(z)\dfrac{d\bar{z}}{dz}$ is invariant under the transformations \eqref{g-a-b}.
 
 It follows from the transformation law \eqref{g-a-b} that collection $|\mu_{\alpha}|^{2}=\mu_{\alpha}\bar\mu_{\alpha}$ on $U_{\al}$ defines a smooth function on $X$. Therefore, the space of Beltrami differentials $\mathcal{B}^{-1,1}(X)$ is a normed space with the $L^{\infty}$-norm
$$\Vert\mu\Vert=\sup_{x\in X}|\mu(x)|.$$

A Beltrami coefficient—an element $\mu\in\mathcal{B}^{-1,1}(X)$ with $\Vert\mu\Vert<1$—corresponds to the Cauchy-Riemann operator
$$\delb-\mu\del :\Omega^{0}(X)\to \Omega^{0,1}(X),$$
defined by the collection of operators $\delb_{\al}-\mu_{\al}\del_{\al}$; as in the case of bundles, we denote by $\cC$ the space of all Cauchy-Riemann operators on the Riemann surface $X$.

As in the case of bundles, each Cauchy-Riemann operator $\delb-\mu\del$ determines a complex structure on the Riemann surface $X$.
Specifically, the analogue of equation \eqref{delb-s} is the Beltrami equation
\begin{equation}\label{C-R-X}
\frac{\del f_{\al}}{\del\z_{\al}}=\mu_{\al}\frac{\del f_{\al}}{\del z_{\al}}\quad\text{on}\quad z_{\al}(U_{\al}).
\end{equation}
There exists an open covering $\mathcal{U}$ of the surface $X$ such that equation \eqref{C-R-X} has a solution $f_{\al}$ which is an orientation-preserving diffeomorphism from the coordinate neighborhood $U_{\al}$ onto its image.
It follows that $\zeta_{\al}=f_{\al}(z_{\al})$ are new complex coordinates on $f_{\al}(U_{\al})$ with holomorphic transition functions
$h_{\al\beta}=\zeta_{\al}\circ\zeta^{-1}_{\beta}=f_{\al}\circ g_{\al\beta}\circ f_{\beta}^{-1}$.

Indeed, applying the Cauchy-Riemann operator $\bar{\partial}_{\beta} - \mu_{\beta}\partial_{\beta}$ to the equality
\begin{equation}\label{new-old}
h_{\alpha\beta}\circ f_{\beta }=f_{\alpha}\circ g_{\alpha\beta},
\end{equation}
we obtain, by a simple calculation:
$$\overline{\partial_{\beta}f_{\beta}}(1-|\mu_{\beta}|^{2})\frac{\partial h_{\alpha\beta}}{\partial\bar\zeta_{\beta}}\circ f_{\beta}=\overline{g'_{\alpha\beta}}\left[(\bar{\partial}_{\alpha}-\mu_{\alpha}\partial_{\alpha})f_{\alpha}\right]\circ g_{\alpha\beta}=0.$$

  \begin{remark} If $g_{\al}$ is another solution to equation \eqref{C-R-X} with the same properties, than the map $g_{\al}\circ f_{\al}^{-1}: f_{\al}(U_{\al})\to g_{\al}(U_{\al})$ is holomorphic, therefore, the collection $g_{\al}\circ g_{\al\beta}\circ g_{\beta}^{-1}$ defines an equivalent complex structure.
\end{remark}
 
 Conversely, it is easy to show that a Cauchy-Riemann operator corresponds to each complex structure on $X$. Indeed, if $\zeta_{\alpha} = f_{\alpha}(z_{\alpha})$ are the coordinate maps of a complex structure on $X$ with holomorphic transition functions $h_{\alpha\beta}$, then differentiating equation \eqref{new-old} with respect to the variables $z_{\beta}$ and $\bar{z}_{\beta}$ shows that the functions $\mu_{\alpha} = \frac{\bar{\partial}_{\alpha} f_{\alpha}}{\partial_{\alpha} f_{\alpha}}$ satisfy the relations \eqref{beltrami-transform}.
  
 The group $\cG$ of orientation-preserving diffeomorphisms of the surface  $X$ acts on the space $\cC$. Specifically, for $h\in\cG$, put $h_{\al}=h\circ z_{\al}$ and let  
 $\zeta_{\al}$ be the coordinate maps for the complex structure corresponding to the Cauchy-Riemann operator $\delb-\mu\del$. Then
 $h\cdot(\delb-\mu\del)$ is the Cauchy-Riemann operator corresponding to the complex structure with the coordinate maps $\zeta_{\al}\circ h_{\al}^{-1}$. 
 Using the chain rule, we obtain
 $$h\cdot(\delb-\mu\del)=\delb-\mu^{h}\del,\quad\text{where}\quad\mu^{h}=\frac{\mu-\lambda_{h}}{1-\overline{\lambda_{h}}\mu},$$
 and $\lambda_{h}=\dfrac{\delb h}{\del h}$ is the Beltrami differential associated with the diffeomorphism $h$.
 
The complex structures $\zeta_{\al}$ and $\zeta_{\al}\circ h^{-1}_{\al}$ are equivalent. It is also easy to show that equivalent complex structures on $X$ are related by an orientation-preserving diffeomorphism of the surface $X$. Thus, the moduli space of complex curves of genus $g$  is the quotient space $$\mathcal{M}_{g}=\cC/\cG,$$
 and the Teichm\"{u}ller space is
 $$T_{g}=\cC/\cG_{0}.$$
 The choice of a complex structure on $S$---the Riemann surface $X$---defines a marked point on $T_{g}$. The moduli space does not depend on this choice, and the Teichmüller spaces 
with different marked points are isomorphic.
  
  As in the derivation of formula \eqref{T-E-M} in Section \ref{moduli-vb}, we find that the holomorphic tangent space $T_{X}\mathcal{M}_{g}$ at a smooth point of $\mathcal{M}_{g}$—corresponding to the equivalence class of a Riemann surface $X$ without automorphisms—coincides with the Dolbeault cohomology group $H^{0,1}_{\bar{\partial}}(X, TX)$ with coefficients in the holomorphic tangent bundle $TX$. Thus, by Dolbeault's theorem, we obtain an isomorphism
$$T_{X}\mathcal{M}_{g}\simeq H^{1}(X, TX)$$
between the tangent space and the cohomology group of the sheaf of holomorphic sections of the bundle $TX$.
This identification corresponds to the map representing local variation in Kodaira-Spencer theory. By Serre duality, the cotangent space $T^{*}_{X}\mathcal{M}_{g}$ is naturally identified with the space of holomorphic quadratic differentials on the Riemann surface $X$—that is, sections in $H^{0}(X,K^{2}_{X})$, where $K_{X}$ is the canonical bundle (the sheaf of holomorphic $1$-forms).
  
 The outlined approach is significantly simplified and made more concrete through the use of the Fuchsian uniformization theorem, the theory of the Beltrami equation, and quasiconformal mappings. We begin with the general definition of a Fuchsian group and the uniformization theorem for orbifolds—compact Riemann surfaces with a finite number of marked points having prescribed multiplicities from the set $\mathbb{N} \cup \{\infty\}$.
  
  As noted above, the upper half-plane $\mathbb{H}$ is a Lobachevsky plane with a non-Euclidean metric—the Poincar\'{e} metric $ds^{2}=\dfrac{dx^{2}+dy^{2}}{y^{2}}$—of constant negative curvature $-1$. 
  
 \begin{definition} A Fuchsian group of the first kind is a discrete subgroup of the group of isometries $\text{PSL}(2,\mathbb{R})$ of the Lobachevsky plane $\mathbb{H}$ that has a fundamental domain of finite non-Euclidean area. 
\end{definition}
In other words, $\Gamma$ is a finitely generated discrete subgroup of $\PSL(2,\RR)$. It has $2g$ hyperbolic generators, $n$ parabolic generators, and $l$ elliptic generators of orders $2\leq m_{1}\leq \cdots\leq m_{l}$, satisfying the condition
$$\chi(\sigma)=2-2g-n- \sum_{i=1}^{l}\left(1-\frac{1}{m_{i}}\right)<0,$$
where the tuple $\sigma=(g;n,m_{1},\dots,m_{l})$ is the signature of the group $\Gamma$. If $n=l=0$, then $\Gamma$ is a strictly hyperbolic Fuchsian group.
   
 Denote by $\HH^{*}$ the union of $\HH$ and all fixed points of the parabolic elements of the group $\Ga$. Then the quotient space $X=\Ga\bk\HH^{*}$, equipped with an appropriately defined topology and complex structure (see the monograph \cite{Shimura} and the literature cited therein), is a compact orbifold of signature $\sigma$. The converse statement is the famous Fuchsian uniformization theorem.  
 
  \begin{theorem} \label{Fuchs} Let $X$ be a compact Riemann surface of genus $g>1$ (or a compact orbifold of signature $\sigma$ with $\chi(\sigma)<0$). Then there exists a unique, up to conjugation in $\text{PSL}(2,\RR)$, strictly hyperbolic Fuchsian group of the first kind $\Gamma$ (or a Fuchsian group of the first kind of signature $\sigma$) such that $$X\simeq \Gamma\bk\HH\quad (\text{or}\quad X\simeq \Gamma\bk\HH^{*}).$$ 
  \end{theorem}
\begin{remark} The Narasimhan-Seshadri theorem---Theorem \ref{NS}---is an analogue of Theorem \ref{Fuchs} for stable vector bundles, which allows one to describe the moduli space of bundles as a character variety (see Corollary \ref{Cor-1}). 
\end{remark}
Let us now represent the Riemann surface $X$—a fixed complex structure on $S$ in the Kodaira-Spencer approach—as the quotient space $\Gamma\backslash\mathbb{H}$. In this setting, the normed linear space $\mathcal{B}^{-1,1}(X)$ of Beltrami coefficients is the space $\mathcal{B}^{-1,1}(\mathbb{H}, \Gamma)$ of smooth functions $\mu$ on $\mathbb{H}$ satisfying the conditions
$$\mu\circ\gamma\frac{\bar\gamma'}{\gamma'}=\mu\quad\text{for all}\quad \gamma\in\Gamma.$$
We extend $\mu\in\mathcal{B}(\mathbb{H}, \Gamma)$ to the lower half-plane $\bar{\mathbb{H}}$ by symmetry,
\begin{equation}\label{symm}
\mu(z)=\overline{\mu(\bar{z})},\quad z\in\bar{\mathbb{H}},
\end{equation}
and, for $\mu\in\mathcal{B}_{1}(\mathbb{H}, \Gamma)=\{\mu\in\mathcal{B}(\mathbb{H}, \Gamma): \|\mu\|_{\infty}<1\}$, consider the Beltrami equation on the entire complex plane $\mathbb{C}$:
\begin{equation}\label{E-B}
\frac{\partial f}{\partial\bar{z}}=\mu \frac{\partial f}{\partial z}.
\end{equation}

It follows from the general theory developed in the works of L. Ahlfors, L. Bers, and B. Boyarski (see the latest edition of Ahlfors' lectures \cite{Ahlfors} with commentaries by C. Earle and I. Kra) that equation \eqref{E-B} has a unique solution $f^{\mu}(z)$ in $\CC$ that fixes the points $0, 1,$ and $\infty$ (i.e., $f(0)=0$, $f(1)=1$, and $f(z)=z+O(1)$ as $z\to\infty$) and is a quasiconformal homeomorphism of the extended complex plane $\hat{\CC}=\CC\cup\{\infty\}$. By virtue of symmetry \eqref{symm}, the mapping $f^{\mu}$ induces a quasiconformal homeomorphism of the upper half-plane $\HH$ and a quasisymmetric homeomorphism of the real axis $\RR$. Moreover, for all $\s\in\Gamma$,
\beeq\label{f-fuchs}
f^{\mu}\circ\s=\s^{\mu}\circ f^{\mu},\quad\text{where}\quad \s^{\mu}\in\mathrm{PSL}(2,\RR),
\eenq
and the set of all $\s^{\mu}$ defines a Fuchsian group $\Gamma^{\mu}=f^{\mu}\circ\Gamma\circ (f^{\mu})^{-1}$.

A Riemann surface is called marked if a standard system of generators for its fundamental group has been chosen (up to conjugacy).
In these terms, the Teichm\"{u}ller space $T_g$ defined above (with a marked point—the Riemann surface $X$) represents the space $T(\Gamma)$
(with a marked point—the Fuchsian group $\Gamma$) of marked Riemann surfaces, defined as the quotient space
\beeq\label{T-g}
T(\Gamma)=\cB_{1}(\HH,\Gamma)/\sim.
\eenq
This space consists of equivalence classes $[\mu]$ of Beltrami coefficients $\mu$, where $\mu_{1}\sim \mu_{2}$ if $\left.f^{\mu_{1}}\right|_{\RR}=\left.f^{\mu_{2}}\right|_{\RR}$.
Here, the complex structure on
$T(\Gamma)$ is uniquely determined by the condition that the natural projection
$$\Phi: \mathcal{B}_{1}(\HH,\Gamma)\to T(\Gamma)$$
is a holomorphic map.

It follows immediately from the Fuchsian uniformization theorem that the hyperbolic metric on $X$ (a Hermitian metric of constant negative curvature $-1$) is the direct image of the Poincar\'{e} metric on $\mathbb{H}$ under the projection $\pi: \mathbb{H} \to X$. Conversely, as shown by Poincar\'{e} \cite{Poincare}, the uniformization theorem itself follows from the existence of a hyperbolic metric.

The hyperbolic metric on $X$ determines a Hermitian metric on the tangent bundle $TX$. By the Hodge theorem, we have an isomorphism
\begin{equation}\label{T-Hodge-2}
H^{0,1}_{\bar{\partial}}(X, TX)\simeq \cH^{0,1}(X, TX),
\end{equation}
where $\cH^{0,1}(X, TX)$ is the space of harmonic Beltrami differentials (cf. the isomorphism \eqref{T-Hodge} for the case of vector bundles). Thus, a Hodge inner product is introduced on the tangent spaces to the Teichm\"{u}ller space $T_g$, defining a Hermitian metric on $T_g$. Remarkably, as shown by A. Weil
\cite{Weil}, this metric can be described in
terms of the Petersson inner product on the space of automorphic forms and is precisely the famous Weil-Petersson metric!

 Specifically, according to the uniformization theorem, the space $H^{0}(X,K^{2}_{X})$ is identified with the space $\cH^{2,0}(\HH,\Gamma)$ of automorphic forms of weight $4$ for the group $\Gamma$—holomorphic functions on $\HH$ satisfying the relations
$$q(\gamma z)\gamma'(z)^{2}=q(z)\quad\text{for all}\quad \gamma\in\Gamma.$$
In turn, the space $\cH^{-1,1}(X,TX)$ is identified with the space $\cH^{-1,1}(\HH,\Ga)$ of Bers-harmonic Beltrami differentials—a subspace of $\mathcal{B}^{-1,1}(\HH,\Ga)$ consisting of Beltrami differentials of the form $\mu(z)=y^{2}\overline{q(z)}$, where $q\in \cH^{2,0}(\HH,\Gamma)$. Thus, we obtain
\begin{equation}\label{WP}
\la\mu_{1},\mu_{2}\ra_{WP}=\int_{X}\mu_{1}\wedge\star\mu_{2}=\int_{F}\overline{q_{1}(z)}q_{2}(z)y^{2}dxdy,
\end{equation}
where $F$ is a fundamental domain of the Fuchsian group $\Gamma$, and $\mu_{1}=y^{2}\bar{q}_{1}, \mu_{2}=y^{2}\bar{q}_{2}\in T_{X}T_{g}\simeq\cH^{0,1}(X,TX)\simeq\cH^{-1,1}(\HH,\Ga)$. This shows that the Weil-Petersson metric is given by the Petersson inner product on the space of automorphic forms of weight $4$.

A. Weil conjectured \cite{Weil}, and Ahlfors proved \cite{A-0}, that this metric is K\"{a}hler; we denote its symplectic form by $\omega_{WP}$. As is evident from definition \eqref{WP}, the Weil-Petersson metric is invariant under the Teichm\"{u}ller modular group and defines a K\"{a}hler metric on $\mathcal{M}_{g}$ in the orbifold sense.
 
 To conclude this section, we describe the relationship between the Teichm\"{u}ller space $T_g$ and the character variety $\mathcal{K}_G$ for the group $G = \mathrm{PSL}(2, \mathbb{R})$. Specifically, consider the representation variety $\mathcal{R} = \mathrm{Hom}(\pi_1, G)$ and associate with each representation $\rho \in \mathcal{R}$ the bundle
$$L_{\rho} = \tilde{S} \times_{\pi_1} \mathbb{H}$$
over the topological surface $S$. Here, $\tilde{S}$ is the universal cover of $S$. The group $\pi_1 = \pi_1(S)$ acts on $\tilde{S}$ by covering transformations and on $\mathbb{H}$ by fractional linear transformations determined by $\rho \in \mathcal{R}$. Let $e(L_{\rho})$ be the Euler class of the bundle $L_{\rho}$; according to the well-known Milnor-Wood inequality, $|e(L_{\rho})| \leq 2g-2$. As proved by W. Goldman \cite{Goldman-2}, the Euler class is maximal—that is, $e(L_{\rho}) = 2g-2$—if and only if $\rho: \pi_1 \to G$ is an isomorphism of $\pi_1$ onto a discrete subgroup of $G$ such that the map
$$S \to X = \rho(\pi_1) \backslash \mathbb{H}$$
preserves orientation. Denote by $\mathcal{R}_{2g-2}$ the connected component\footnote{As shown in \cite{Goldman-3}, the variety $\mathcal{R}$ has $4g-3$ connected components distinguished by the Euler class $e(L_{\rho})$.} of $\mathcal{R}$ corresponding to the maximal Euler class $2g-2$. 

An analogue of Corollary \ref{Cor-1} is the following statement, which follows from Goldman's theorem and the Fuchsian uniformization theorem.
\begin{Corollary} \label{Cor-2}. There exists an isomorphism of real-analytic manifolds
$$T_{g}\simeq \R_{2g-2}/G.$$
\end{Corollary}
Thus, we obtain an isomorphism
\begin{equation}\label{M-K-2}
T_{X}T_{g}\simeq H^{1}(\pi_{1},\g_{\Ad\rho})
\end{equation}
between the space of harmonic Beltrami differentials and the group cohomology $H^{1}(\pi_{1},\g_{\Ad\rho})$ of the fundamental group $\pi_{1}$ with coefficients in the Lie algebra $\g=\frak{sl}(2,\RR)$, viewed as a $\pi_{1}$-module via the adjoint representation $\Ad\rho$.
The isomorphism \eqref{M-K-2} is an analogue of the isomorphism \eqref{M-K} in the case of bundles. Under this identification, it is convenient to realize the Lie algebra $\g$ as the Lie algebra of holomorphic vector fields on $\CC\PP^{1}$, and the group cohomology classes as Bers cocycles.

The latter are easily determined using the solution $f^{\mu}$ to the Beltrami equation discussed above. Specifically, for small $t$, let $\gamma^{t\mu}$ denote the element of the Fuchsian group $\Gamma^{t\mu}$, set
$\dot\gamma^{\mu}(z)=\left.\dfrac{d}{dt}\right|_{t=0}\gamma^{t\mu}(z)$, and consider the quadratic polynomial
$P^{\mu}_{\gamma}(z)=\dfrac{\dot\gamma^{\mu}(z)}{\gamma'(z)}$.
Then $\chi^{\mu}(\gamma)=P^{\mu}_{\gamma^{-1}}$
is the Bers cocycle $\chi^{\mu}\in Z^{1}(\pi_{1},\g_{\Ad\rho})$ corresponding to the harmonic Beltrami differential $\mu$. In this context, Eichler-Shimura cocycles are defined as periods of holomorphic Eichler integrals for automorphic forms of weight $4$, realizing group cohomology with coefficients in the complexification $\g^{\CC}$ of the Lie algebra $\g$
(for details, see, e.g., \cite{Kra}, where general Kleinian groups are considered).

Goldman's theorem \cite{Goldman-1} states that, upon identifying Teichm\"{u}ller space with the character variety, the symplectic form $\omega_{WP}$ coincides with the Goldman symplectic form $\omega_{G}$. Its rather straightforward proof relies on a calculation by Shimura \cite{Shimura-0} and a simple relationship between Bers cocycles and Eichler-Shimura cocycles (see, e.g., \cite{Kra}).

\begin{remark} \label{Orbi} The Teichm\"{u}ller space $T_{\sigma}$ and the moduli space $\mathcal{M}_{\sigma}$ of compact orbifolds of signature $\sigma=(g; k,m_{1},\dots,m_{l})$ with $\chi(\sigma)<0$ are defined analogously. Using the push-forward of the Poincar\'{e} metric under the projection $\pi:\mathbb{H}^{\ast}\to X$ (which is singular at the marked points of the orbifold $X$), we obtain an isomorphism
$$T_{X}T_{\sigma}\simeq\cH^{-1,1}(X,TX)=\cH^{-1,1}(\mathbb{H},\Gamma).$$
Here, $\cH^{-1,1}(X,TX)$ consists of $L^{2}$-harmonic (in the sense of Bers) Beltrami differentials of the form $\mu(z)=y^{2}\overline{q(z)}$ with
$q\in\cH^{2,0}(\mathbb{H},\Gamma)$, where $\cH^{2,0}(\mathbb{H},\Gamma)$ is the space of cusp forms of weight $4$ for the Fuchsian group $\Gamma$.

The Weil-Petersson Hermitian metric on $T_{\sigma}$ and $\mathcal{M}_{\sigma}$ is defined in the standard way:
\begin{equation}\label{WP-orbi}
\langle\mu_{1},\mu_{2}\rangle_{WP}=\int_{X}\mu_{1}\wedge\star\mu_{2}=\int_{F}\mu_{1}(z)\overline{\mu_{2}(z)}\frac{dxdy}{y^{2}},
\end{equation}
where $\mu_{1},\mu_{2}\in T_{X}T_{\sigma}$. The integrals in \eqref{WP-orbi} converge because cusp forms decay rapidly at the cusps of the group $\Gamma$.
Similar to the compact case, an analogue of Corollary \ref{Cor-2} is proved, and it is shown that the symplectic form $\omega_{WP}$ coincides with the Goldman symplectic form $\omega_{G}$ (see \cite{T} and the references therein).
\end{remark}

 \section{Projective and affine structures}\label{projective}
 
 \subsection{Structures on curves}\label{proj3.1}
 Following the classic survey by A.N. Tyurin \cite{Tyurin}, we begin by describing projective and affine structures on algebraic curves.
 
 Let $X$ be a Riemann surface—that is, a smooth, oriented, compact surface with a complex-analytic atlas $\{(U_{\alpha}, z_{\alpha})\}_{\alpha \in A}$ and holomorphic transition functions $g_{\alpha\beta} = z_{\alpha} \circ z_{\beta}^{-1}$. 
If the transition functions $g_{\alpha\beta}$ are given by fractional linear transformations, then the atlas $\{(U_{\alpha}, z_{\alpha})\}_{\alpha \in A}$ defines a \emph{projective structure} on $X$. 
If the transition functions $g_{\alpha\beta}$ are affine (additive) transformations, then the corresponding structure is called an \emph{affine} (\emph{additive}) structure.

It is easy to show that a unique affine structure exists on a complex torus (a Riemann surface of genus 1), whereas no affine structures exist on a Riemann surface of genus $g > 1$.
Therefore, we restrict our attention to projective structures on a Riemann surface $X$ of genus $g > 1$.

A projective structure on $X$ uniquely determines a projective structure on the universal cover $\tilde{X}$. If we realize $\tilde{X}$ as the Lobachevsky plane $\mathbb{H}$ and the fundamental group $\pi_1$ of the surface $X$ as a Fuchsian group $\Gamma$ such that $X \simeq \Gamma \backslash \mathbb{H}$, then the projective structure on $\tilde{X}$ is given by a holomorphic map $f: \tilde{X} \to \hat{\mathbb{C}}$ such that $f' \neq 0$ and
\beeq\label{dev}
f \circ \sigma = \rho(\sigma) \cdot f \quad \text{for all} \quad \sigma \in \Gamma,
\eenq
where $\rho$ is a representation of $\pi_1$ into $G = \mathrm{PSL}(2, \mathbb{C})$. A conformal map $f: \tilde{X} \to \hat{\mathbb{C}}$ satisfying \eqref{dev} is called a \emph{developing map}. Conversely, every map satisfying \eqref{dev} defines a projective structure on $X$. In particular, the Fuchsian uniformization of a Riemann surface $X$ determines a so-called Fuchsian projective structure; in this case, the developing map is the identity automorphism of $\mathbb{H}$, given by  $f(z)=z$.

\begin{lemma} If the genus of the Riemann surface $X$ is greater than $1$, then the representation $\rho:\pi_{1}\to G$ associated with the map \eqref{dev} is irreducible, and the image $\rho(\pi_{1})$ is not contained in $\mathrm{PU}(2)$.
\end{lemma}
\begin{proof} Indeed, if the representation $\rho$ is reducible, then, up to conjugation in $G$,
$$\rho(\s)=\begin{pmatrix} * & *\\ 0 & *\end{pmatrix}\quad\text{for all}\quad \s\in\pi_{1},$$
which defines an affine structure on $X$—a contradiction with the condition $g>1$. If, on the other hand, $\rho(\pi_{1})\subset\mathrm{PU}(2)$, then the pullback of the ``round metric'' on the Riemann sphere $\CC\PP^{1}$ under the developing map $f$ is a metric of constant positive curvature on $X$, which again contradicts the condition $g>1$.
\end{proof}

A projective structure on a given surface $S$ is an equivalence class of complex analytic atlases with fractional linear transition functions.
The group $\mathcal{G}$ of orientation-preserving diffeomorphisms acts on the set of all projective structures on $S$, and the corresponding quotient space $\cP_g$ is the space of projective structures on Riemann surfaces. This yields a fibration $\cP_g \to \mathcal{M}_g$, in which the fiber over a Riemann surface $X$ is the space of projective structures on $X$. A more detailed description is given below.

\subsection{Projective connections}\label{proj3.2}
Projective structures on a Riemann surface of genus $g>1$ are described in terms of projective connections and the Schwarzian derivative.

Recall that the Schwarzian derivative $S(f)$ of a locally uni map was introduced by Lagrange in 1779 as
$$S(f)=\frac{f'''}{f'}-\frac{3}{2}\left(\frac{f''}{f'}\right)^{2},$$
where the prime denotes the derivative with respect to $z$ (for a detailed derivation of this formula and its history, see \cite{Tyurin}). The Schwarzian derivative has the important property
\begin{equation}\label{Caley}
S(f\circ g)=S(f)\circ g (g')^{2}+S(g),
\end{equation}
known as the Cayley identity. The Schwarzian derivative of a fractional linear transformation vanishes. Conversely, it follows from the proof of Proposition \ref{PC} given below that if $S(f)=0$ on an open set $U\subseteq\CC$, then $f$ is a fractional linear transformation.

Let $\{(U_{\alpha}, z_{\alpha})\}_{\alpha\in A}$ be a complex analytic atlas for $X$ with transition functions $g_{\alpha\beta}=z_{\alpha}\circ z_{\beta}^{-1}$. Applying the Schwarzian derivative to the relation
$$g_{\alpha\beta}\circ g_{\beta\sigma}=g_{\alpha\sigma}\quad\text{on}\quad z_{\sigma}(U_{\alpha} \cap U_{\beta}\cap U_{\sigma}),$$
and using \eqref{Caley}, we obtain:
$$S(g_{\alpha\beta})\circ g_{\beta\sigma}\left(\frac{dg_{\beta\sigma}}{dz_{\sigma}}\right)^{2}+S(g_{\beta\sigma})=S(g_{\alpha\sigma}).$$
Thus, the holomorphic functions $S(g_{\alpha\beta})\circ z_{\beta}$ on $U_{\alpha}\cap U_{\beta}$ define a $1$-cocycle of the sheaf of holomorphic sections of the bundle $K^{2}_{X}$, where $K_{X}=T^{\ast}X$ is the holomorphic cotangent bundle (canonical bundle) on the Riemann surface $X$. By Serre duality,
$$H^{1}(X,K_{X}^{2})\simeq H^{0}(X,K_{X}^{-1})^{\ast}=\{0\}$$
if the genus $g>1$. Therefore, there exist holomorphic functions $h_{\alpha} : U_{\alpha}\to\mathbb{C}$ such that
$$S(g_{\alpha\beta})\circ z_{\beta}=h_{\beta} - h_{\alpha}(g'_{\alpha\beta}\circ z_{\beta})^{2}\quad\text{on}\quad U_{\alpha} \cap  U_{\beta}.$$

\begin{definition} A \emph{projective connection} on a Riemann surface $X$ with an atlas $\{(U_{\alpha}, z_{\alpha})\}_{\alpha\in A}$ and transition functions $g_{\alpha\beta}$ is a collection of holomorphic functions $h=\{h_{\alpha} : U_{\alpha}\to\mathbb{C}\}$ satisfying the condition: 
\beeq\label{proj-conn}
h_{\beta} = h_{\alpha}(g'_{\alpha\beta}\circ z_{\beta})^{2}+S(g_{\alpha\beta})\circ z_{\beta} \quad\text{on}\quad U_{\alpha}\cap U_{\beta}.
\eenq
\end{definition}
The set $\cP(X)$ of projective connections on $X$ is an affine space over the vector space $H^{0}(X,K_{X}^{2})$ of holomorphic quadratic differentials on the Riemann surface $X$. The following statement is classical.
\begin{proposition} \label{PC} The set $\cP(X)$ of projective connections on a Riemann surface $X$ is in one-to-one correspondence with the set of projective structures on $X$.
\end{proposition}
\begin{proof} Let $h=\{h_{\alpha}\}$ be a projective connection on $X$. Consider the Schwarzian differential equation on $U_{\alpha}$:
$$S(u_{\alpha})=h_{\alpha}.$$
As is well known, its solution $u_{\alpha}$ is the ratio $y^{(1)}_{\alpha}/y^{(2)}_{\alpha}$ of two linearly independent solutions to the second-order linear equation
\beeq\label{2-order}
\frac{d^{2}y_{\alpha}}{dz_{\alpha}^{2}}+\frac{1}{2}h_{\alpha}y_{\alpha} =0\quad\text{on}\quad U_{\alpha},
\eenq
where $y^{(2)}_{\alpha}$ and $du_{\alpha}/dz_{\alpha}$ do not vanish on $U_{\alpha}$. It follows immediately that if $S(u_{\alpha})=0$, then $u_{\alpha}$ is a fractional linear transformation. Furthermore, the holomorphic functions $u_{\alpha} = u_{\alpha}(z_{\alpha})$ can be viewed as complex coordinates on $X$ with transition functions
$$h_{\alpha\beta} = u_{\alpha} \circ g_{\alpha\beta} \circ u_{\beta}^{-1}.$$
Applying the Schwarzian derivative to the equation $h_{\alpha\beta} \circ u_{\beta} = u_{\alpha} \circ g_{\alpha\beta}$ and using the Cayley relation, we immediately find that $S(h_{\alpha\beta}) = 0$. Thus, the functions $h_{\alpha\beta}$ are fractional linear transformations. Choosing a different solution to the Schwarzian equation determines an equivalent flat structure.

Conversely, if, with respect to the complex coordinates $z_{\alpha}$ and transition functions $g_{\alpha\beta}$, a projective structure on $X$ is defined by coordinates $u_{\alpha}=u_{\alpha}(z_{\alpha})$ with fractional linear transition functions $h_{\alpha\beta}=u_{\alpha}\circ u_{\beta}^{-1}$, then the collection $h_{\alpha}=S(u_{\alpha})$ constitutes a projective connection.
\end{proof}
From this, we immediately see that
\begin{equation}\label{P-M}
\pi: \cP_{g}\to\mathcal{M}_{g}
\end{equation}
is a holomorphic bundle. Its fibers over smooth points of $\mathcal{M}_{g}$ are affine spaces $\cP(X)$ modeled on the vector spaces $H^{0}(X,K^{2}_{X})$. By Serre duality, $H^{0}(X,K^{2}_{X})\simeq T^{*}_{X}\mathcal{M}_{g}$, so \eqref{P-M} is an affine bundle over the cotangent bundle $T^{*}\mathcal{M}_{g}$. Considering the pullback of the bundle \eqref{P-M} under the natural projection
$$p:T_{g}\to T_{g}/\text{Mod}_{g}\simeq\mathcal{M}_{g},$$
we obtain a holomorphic affine bundle
$$\pi: p^{*}\cP_{g}\to T_{g}$$
of projective structures on marked Riemann surfaces. By a slight abuse of notation, we will continue to denote $p^{*}\cP_{g}$ simply as $\cP_{g}$.

A projective structure on $X \simeq \Sigma \setminus \Omega$ is associated with every covering $\pi: \Omega \to X$ of a Riemann surface $X$ by a planar domain $\Omega \subset \hat{\mathbb{C}}$ with a group of covering transformations $\Sigma \subset G = \mathrm{PSL}(2, \mathbb{C})$. Specifically, in terms of an atlas $\{(U_{\alpha}, z_{\alpha})\}_{\alpha \in A}$ on $X$, the corresponding projective connection $h$ is given by the formula
\beeq\label{proj-0}
h_{\alpha} = S(\pi^{-1}_{\alpha} \circ z^{-1}_{\alpha}) \circ z_{\alpha},
\eenq
where $\pi^{-1}_{\alpha}: U_{\alpha} \to \Omega$ is a section of the covering $\pi: \Omega \to X$ over $U_{\alpha}$. Here, the Schwarzian derivative $S(\pi^{-1}_{\alpha} \circ z^{-1}_{\alpha})$ is calculated with respect to the local coordinate on $z_{\alpha}(U_{\alpha}) \subseteq \mathbb{C}$ and is independent of the choice of the section $\pi^{-1}_{\alpha}$ over $U_{\alpha}$. By a slight abuse of notation, we will use the notations $h_{\alpha} = S(\pi^{-1}_{\alpha})$ and $h = S(\pi^{-1})$, as well as the notation $h_{\Sigma}$, to emphasize the dependence on the covering group $\Sigma$.

Indeed, by applying the Schwarzian derivative to the relation
$$\pi^{-1}_{\alpha}\circ g_{\alpha\beta}=\sigma_{\alpha\beta}\circ \pi^{-1}_{\beta}
,\quad\text{where}\quad\sigma_{\alpha\beta}\in\Sigma,$$
and using the Cayley identity and the property of the Schwarzian derivative for fractional linear transformations, we obtain the transformation law for the projective connection \eqref{proj-conn}.

The Fuchsian uniformization $X\simeq \Gamma\backslash\mathbb{H}$ of a Riemann surface $X$ determines a universal covering $\pi_{F}: \mathbb{H}\to X$ and defines a \emph{Fuchsian projective connection} $h_{F}$. It follows from Theorem \ref{Fuchs} that this projective connection determines a smooth section $\sigma_{F}$ of the bundle $\mathcal{P}_{g}\to\mathcal{M}_{g}$.

As first noted by Poincar\'{e} \cite{Poincare}, the projective connection $h_{F}$ 
can be expressed quite simply in terms of the hyperbolic metric on the Riemann surface $X$. Specifically, given an atlas $\{(U_{\alpha}, z_{\alpha})\}_{\alpha\in A}$,
the Hermitian metric on $U_{\alpha}$ takes the form $e^{\varphi_{\alpha}}|dz_{\alpha}|^{2}$, and the condition of constant negative curvature $-1$ leads to the so-called 
\emph{Liouville equation}:
\beeq\label{Liov-0}
\frac{\partial^{2}\varphi_{\alpha}}{\partial z_{\alpha}\partial\bar{z}_{\alpha}}=\frac{1}{2}e^{\varphi_{\alpha}}\quad\text{on}\quad U_{\alpha},
\eenq
where
$$\varphi_{\alpha}\circ g_{\alpha\beta}+\log|g'_{\alpha\beta}|^{2}=\varphi_{\beta}\quad\text{on}\quad U_{\alpha}\cap U_{\beta}.$$
Using the universal covering $\pi_{F}: \HH\to X$, we immediately obtain:
\beeq\label{Liov-formula}
e^{\vp_{\al}}=\frac{\vert(\pi_{\al}^{-1})'|^{2}}{(\im \pi_{\al}^{-1})^{2}},
\eenq
and an easy calculation leads to an explicit formula for the Fuchsian projective connection:
\beeq\label{SET}
h_{\al}=\frac{\del^{2}\vp_{\al}}{\del z_{\al}^{2}}-\frac{1}{2}\left(\frac{\del\vp_{\al}}{\del z_{\al}}\right)^{\!2}.
\eenq
used by Poincar\'{e} \cite{Poincare} to prove the uniformization theorem\footnote{Using modern terminology, Poincar\'{e} in \cite{Poincare} 
proved the existence of a hyperbolic metric on an orbifold $X$ with a negative Euler characteristic and showed that the monodromy group of a differential
equation \eqref{2-order} with the projective connection \eqref{SET} is a Fuchsian group uniformizing $X$.} using the Liouville equation. In physics terminology, the expression $T_{\alpha} = \partial_{\alpha}^2 \varphi_{\alpha} - \frac{1}{2}(\partial_{\alpha} \varphi_{\alpha})^2$ — denoted by $T_{\varphi} = \partial^2 \varphi - \frac{1}{2}(\partial \varphi)^2$ — is the $(2,0)$-component of the energy-momentum tensor of Liouville theory on a Riemann surface $X$.

Let us now return to the general covering $\pi: \Omega \to X$ of a Riemann surface $X$ by a plane domain $\Omega \subset \hat{\mathbb{C}}$ with the complex coordinate $z$ and covering group $\Sigma$.
The developing map $f$ of the corresponding projective connection $h$ is determined by the commutative diagram:
\beeq\label{tr-cd}
\begin{tikzcd}
  \mathbb{H} \arrow{r}{f} \arrow{d}[swap]{\pi_{F}}
    & \Omega \arrow{dl}{\pi}\\
X& \end{tikzcd} 
\eenq
This map defines a hyperbolic metric $e^{\varphi}|dz|^{2}$ on the domain $\Omega$ by the formula \eqref{Liov-formula}, which involves the inverse map $f^{-1}$.
Since
$$f\circ\s=\sigma\circ f,\quad\text{where}\quad \s\in\Gamma\;\;\text{and}\;\; \sigma\in\Sigma,$$
the function $e^{\vp(z)}$ on $\Omega$ is well-defined, and
$$e^{\vp(\sigma z)}|\sigma'(z)|^{2} =e^{\vp(z)}\quad\text{for all}\quad\sigma\in\Sigma.$$
It follows that the Schwarzian derivative of the multivalued function $f^{-1}$ on $\Omega$ is an automorphic form of weight $4$ on $\Omega$ for the group $\Sigma$. This form
coincides with the energy-momentum tensor $T_{\vp} = \del^{2}\vp-\dfrac{1}{2}(\del\vp)^{2}$ of the hyperbolic metric on $\Omega$.
Applying the Schwarzian derivative to the relation $\pi_{F}^{-1}=f^{-1}\circ \pi^{-1}$
and using the Cayley identity, we obtain
\beeq\label{T-Sigma}
\pi_{*} T_{\vp}=h_{F}-h_{\Sigma},
\eenq
where $\pi_{*}T_{\vp}=T_{\vp}\circ\pi^{-1}(\pi^{-1})'^{\;2}$ is the pushforward of the quadratic differential $T_{\vp}$ on $\Omega$ under the map $\pi:\Omega\to X$.
In other words, the pullback of the quadratic differential $h_{F} - h_{\Sigma}$ on $X$ under the projection $\pi$ is the energy-momentum tensor $T_{\vp}$ on the domain $\Omega$.

Let us now present two important examples of this general construction.

\begin{example}[Schottky uniformization] Recall (see \cite{ZT-Sch} and references therein) that a Schottky group is a free, finitely generated, strictly loxodromic Kleinian group. Let $\Sigma$ be a Schottky group of rank $g > 1$, where $g$ is the number of generators. The domain of discontinuity $\Omega \subset \hat{\mathbb{C}}$ of the group $\Sigma$ is connected, and its limit set $\Lambda = \hat{\mathbb{C}} \setminus \Omega$ is a Cantor set. The group $\Sigma$ acts freely on $\Omega$, and the quotient space $\Sigma \setminus \Omega$ is a compact Riemann surface of genus $g$. A Schottky group is called marked if a free generating set $L_{1}, \dots, L_{g}$ has been chosen for it. A marked Schottky group is called normalized if the fractional linear transformation $L_{1}$ has $0$ and $\infty$ as its attracting and repelling fixed points, respectively, and $L_{2}$ has $1$ as its attracting fixed point.
The quotient space of the set of marked Schottky groups of rank $g > 1$ under the adjoint action of the group $G=\mathrm{PSL}(2,\mathbb{C})$ (the space of marked normalized Schottky groups) is a complex manifold $\mathfrak{S}_{g}$ of dimension $3g-3$, called the \emph{Schottky space}.

According to the classical retrosection theorem, 
any compact Riemann surface $X$ can be represented as 
$$X=\Sigma\bk\Omega,$$ 
where $\Omega$ is the domain of discontinuity of some Schottky group $\Sigma$.
Moreover, if $X$ is a marked Riemann surface with a standard system of generators $a_{1},\dots,a_{g}, b_{1},\dots,b_{g}$ for the fundamental group $\pi_{1}(X)$, 
then the group $\Sigma$ can be chosen 
such that the covering group of the map $\Omega\to X$ coincides with the smallest normal subgroup $\mathcal{N}$ of $\pi_{1}(X)$ containing the elements $a_{1},\dots, a_{g}$.
The group $\Sigma$ is then naturally isomorphic to the quotient group $\pi_{1}(X)/\mathcal{N}$ 
and is uniquely determined up to conjugation. The projective connection $h_{S}=S(\pi^{-1})$, where $\pi : \Omega\to X$, is called the \emph{Schottky projective connection}.
From formula \eqref{T-Sigma}, we find that the energy-momentum tensor $T_{\vp}$ of the hyperbolic metric on the domain of discontinuity $\Omega$ is the pullback, under the map $\pi$, of the difference between the Fuchsian and Schottky projective connections.

The above-mentioned correspondence  between marked Riemann surfaces and marked Schottky groups induces a complex analytic covering $T_{g}\to\frak{S}_{g}$. Furthermore, the Schottky projective connection determines a holomorphic section $\sigma_{S}$ of the affine bundle of projective structures 
$$\pi:\cP_{g}\to\frak{S}_{g}$$ over the Schottky space.
\end{example}
\begin{example}[Quasi-Fuchsian uniformization]  \label{qF-ex} 
Recall that a quasi-Fuchsian group is a finitely generated, purely loxodromic Kleinian group $\Sigma$ whose domain of discontinuity has two simply connected components, $\Omega$ and $\Omega^*$. The limit set $\Lambda = \hat{\mathbb{C}} \setminus (\Omega \cup \Omega^*)$ is a Jordan curve. Bers's simultaneous uniformization theorem for Riemann surfaces $X$ and $Y$ of opposite orientation and genus $g > 1$ states that there exists a unique (up to conjugation in $G$) quasi-Fuchsian group $\Sigma$ such that
$$X \simeq \Sigma \setminus \Omega \quad \text{and} \quad Y \simeq \Sigma \setminus \Omega^*.$$
In the case where $Y = \bar{X}$ is the mirror image of the Riemann surface $X$ (i.e., the surface $X$ with the opposite orientation), simultaneous uniformization reduces to Fuchsian uniformization: $X \simeq \Gamma \setminus \mathbb{H}$ and $\bar{X} \simeq \Gamma \setminus \bar{\mathbb{H}}$.

By fixing a Riemann surface $Y$, we obtain a quasi-Fuchsian uniformization of an arbitrary Riemann surface $X \simeq \Sigma \setminus \Omega$ and its corresponding projective structure.
Specifically, the developing map $f$ from the commutative diagram \eqref{tr-cd} is the Riemann map between the simply connected domains $\mathbb{H}$ and $\Omega$. The projective connection $h_{qF} = S(\pi^{-1})$,
where $\pi$ is the covering map $\Omega \to X$, is called the \emph{quasi-Fuchsian projective connection}. Formula \eqref{T-Sigma} holds,
where $T_{\varphi}$ is the energy-momentum tensor of the hyperbolic metric on the connected component $\Omega$ of the domain of discontinuity of the quasi-Fuchsian group. Thus,
we obtain a section $\sigma_{qF}$ of the holomorphic bundle $\pi: \cP_g \to T_g$.
\end{example}
Bers' simultaneous uniformization theorem is easily proved using the Beltrami equation \eqref{E-B}. Specifically,
we realize the mirror image $\bar{Y}$ of the Riemann surface $Y$ as $\bar{Y}=\Gamma\bk\HH$ and extend the Beltrami coefficient $\mu\in \mathcal{B}^{-1,1}_{1}(\HH,\Gamma)$
by zero to the lower half-plane $\bar\HH$. For such a Beltrami coefficient on $\CC$, let $f_{\mu}$ denote the solution to the Beltrami equation
that fixes the points $0, 1$, and $\infty$ (cf. the solution $f^{\mu}$ introduced in Sec. \ref{moduli-curves}). The function $f_{\mu}$ is holomorphic in $\bar\HH$, and its Schwarzian derivative $S(f_{\mu})$ is
an automorphic form of weight $4$ for the group $\Gamma$ on $\bar\HH$. It is straightforward to show that this yields a mapping
$$T(\Gamma) \ni [\mu]\mapsto \left.S(f_{\mu})\right|_{\bar\HH}\in\cH^{2,0}(\bar\HH,\Gamma)$$
called the Bers embedding, where the space $T(\Gamma)$ was introduced in \eqref{T-g}. 
It is shown that its image is an open subset of the complex vector space $\mathcal{H}^{2,0}(\bar{\mathbb{H}}, \Gamma)$; therefore, the Bers embedding defines a complex structure on $T(\Gamma)$.

From the Beltrami equation, we immediately obtain
$$f_{\mu}\circ\s=\s_{\mu}\circ f_{\mu}\quad\text{for all}\quad\s\in\Gamma,$$
where the fractional linear transformations $\gamma_{\mu}$ form a quasi-Fuchsian group $\Gamma_{\mu}$. The domain of discontinuity of this group is the union of two components $\Omega_{\mu}=f_{\mu}(\HH)$ and $\Omega^{*}_{\mu}=f_{\mu}(\bar\HH)$. Furthermore, it is easy to verify that the mapping
$$J_{\mu}=f_{\mu}\circ (f^{\mu})^{-1} :\HH\to\Omega_{\mu}$$ is holomorphic
and satisfies the intertwining relation
\beeq\label{dev-qf}
J_{\mu}\circ\s^{\mu}=\s_{\mu}\circ J_{\mu}\quad\text{for all}\quad\s^{\mu}\in\Gamma^{\mu},
\eenq
where $\Gamma^{\mu}$ is the Fuchsian group introduced in \eqref{f-fuchs}.
Therefore,
$$X_{\mu}\simeq\Gamma_{\mu}\bk\Omega_{\mu}\simeq \Gamma^{\mu}\bk\HH= X^{\mu}
\quad\text{and}\quad \Gamma_{\mu}\bk\Omega^{*}_{\mu}\simeq \Gamma\bk\bar\HH= Y.$$
Since the given Riemann surface $X$ is isomorphic to the surface $X^{\mu}$ for some $\mu\in \mathcal{B}^{-1,1}_{1}(\HH,\Gamma)$, the quasi-Fuchsian group
$\Sigma=\Gamma_{\mu}$ simultaneously uniformizes the Riemann surfaces $X$ and $Y$. The quasiconformal mapping $f_{\mu}$ depends holomorphically on $\mu\in\cB_{1}(\HH,\Gamma)$;
therefore, $\sigma_{qF}$ is a holomorphic section of the bundle $\pi:\cP_{g}\to T_{g}$.
Moreover, the Bers embedding defines the so-called universal Teichm\"{u}ller curve—a holomorphic family of marked Riemann surfaces $\cT_{g}$ with a natural
projection, which is a holomorphic map
\beeq\label{C-T}
\pi: \cT_{g}\to T_{g},\quad\text{where}\quad \pi^{-1}(\mu)=X_{\mu}\simeq\Gamma_{\mu}\bk\Omega_{\mu}.
\eenq

The map $J_{\mu}$ is a developing map for the quasi-Fuchsian projective connection $h_{qF}$ on $X \simeq X_{\mu}$. As in the previous examples, the energy-momentum tensor of the hyperbolic metric on a component of the domain of discontinuity $\Omega_{\mu}$ is the pullback, under the map $\Omega_{\mu} \to X_{\mu}$, of the difference between the Fuchsian and quasi-Fuchsian projective connections.
 \subsection{Liouville action, accessory parameters and Weil-Petersson metric}\label{proj3.3}
 Let us begin with the classical case of the uniformization of rational curves. Specifically, let $X = \mathbb{C} \setminus \{z_1, \dots, z_{n-3}, 0, 1\}$ be a Riemann surface of genus 0 with $n$ punctures. By the uniformization theorem (Theorem \ref{Fuchs}),
$$X \simeq \Gamma \backslash \mathbb{H},$$
where $\Gamma$ is a Fuchsian group of signature $(0, n)$. In his initial approach to the uniformization problem, Poincar\'{e} \cite{Poin-1} considered a second-order linear differential equation on the complex plane $\mathbb{C}$ with regular singular points at $z_1, \dots, z_{n-3}, 0, 1$, and $\infty$:
\beeq\label{P-DE}
\frac{d^{2}y}{dz^{2}}+\frac{1}{2}Q(z)y=0,\quad Q(z)=\sum_{i=1}^{n-1}\left(\frac{1}{2(z-z_{i})^{2}}+\frac{c_{i}}{z-z_{i}}\right),
\eenq
and proved that one could choose accessory parameters $c_1, \dots, c_{n-3}$ (with the coefficients $c_{n-2}$ and $c_{n-1}$ being directly expressible in terms of them) such that the monodromy group of the equation would be the Fuchsian group $\Gamma$ of signature $(0, n)$ uniformizing the Riemann surface $X$. Poincar\'{e}'s proof relied on a complicated continuity method and contained gaps.
 
 From Theorem \ref{Fuchs}, we immediately obtain that
\begin{equation}\label{Q-F}
Q(z)=S(\pi^{-1}_{F})(z),\quad\text{where}\quad \pi_{F}:\HH\to X\simeq\Gamma\bk\HH,
\end{equation}
so the accessory parameters are smooth functions on $\M_{0,n}$.

The accessory parameters are also naturally related to the hyperbolic metric on $X$.
This metric is the complete Hermitian metric $e^{\vp(z)}|dz|^{2}$, where $z$ is a global coordinate on $X$ and $\vp$ satisfies the Liouville equation
$$\frac{\del^{2}\vp}{\del z\del\z}=\frac{1}{2}e^{\vp}$$
with the asymptotic behavior
$$e^{\vp(z)}\simeq\frac{1}{r^{2}_{i}\log^{2}r_{i}}\quad \text{as}\quad r_{i}=|z-z_{i}|\to 0$$
for $i=1,\dots, n-1$, and
$$e^{\vp(z)}\simeq \frac{1}{|z|^{2}\log^{2}|z|}\quad \text{as}\quad z\to\infty.$$
From \eqref{Liov-formula} and \eqref{Q-F}, we immediately see that
$Q=T_{\vp}$ is the energy-momentum tensor of the hyperbolic metric on $X$.

By considering the semiclassical limit of conformal Ward identities in quantum Liouville theory, A. M. Polyakov conjectured that the suitably regularized critical value of the action functional for the Liouville equation---known as the Liouville action---serves as a generating function for the accessory parameters of Fuchsian uniformization. This assertion, along with  the relationship between the accessory parameters and the Weil-Petersson metric on the moduli space $\mathcal{M}_{0,n}$, was proved in the work of P. G. Zograf and the author \cite{ZT-0}.

Specifically, we define the Liouville action by the formula
$$S(z_{1},\dots,z_{n-3})=\lim_{\vep\to 0}\left\{\int_{X_{\vep}}\left(\left|\frac{\pa\vp}{\pa z}\right|^{2}+e^{\vp}\right)d^{2}z+2\pi n\log\vep + 4\pi(n-2)\log|\log\vep|\right\},$$
where $X_{\vep}=X\setminus\cup_{i=1}^{n-1}\{|z-z_{i}|<\vep\}\cup\{|z|>1/\vep\}$. The function $S$ is the Euler-Lagrange functional for the Liouville equation, evaluated at its extremal—the function $\vp$.

\begin{theorem} \label{S-0-n} The Liouville action is a real-analytic function $S : \mathcal M_{0,n}\to\RR$, satisfying the properties:
$$c_{i} =-\frac{1}{2\pi}\frac{\del S}{\del z_{i}}\quad\text{и}\quad
 \frac{\del^{2} S}{\del z_{i}\del\z_{j}} =\left\la\frac{\del}{\del z_{i}},\frac{\del}{\del z_{j}}\right\ra_{WP},\quad i,j=1,\dots, n-3.$$
 \end{theorem}
\begin{Corollary} The accessory parameters are in involution with respect to the Poisson bracket, associated with the symplectic form $\omega_{WP}$:
$$\{c_{i}, c_{j}\}_{WP}=0.$$
\end{Corollary}
  
  The Liouville action for the case of Schottky uniformization is defined in a similar way. Specifically, let $\Sigma$ be a marked, normalized Schottky group with generators $L_{1},\dots, L_{g}$ and domain of discontinuity $\Omega$, and let $F$ be the fundamental domain of the group $\Sigma$ in $\Omega$, bounded by non-intersecting Jordan curves $C_{1}, C'_{1},\dots, C_{g},C'_{g}$ such that $C'_{i}=-L_{i}(C_{i})$, $i=1,\dots,g$. We set (see \cite{ZT-Sch}):
\begin{gather*}
S=\int_{F}\left(\left|\frac{\partial\varphi}{\partial z}\right|^{2}+e^{\varphi}\right)d^{2}z +\frac{\sqrt{-1}}{2}\sum_{i=2}^{g}\int_{C_{i}}\varphi\left(\frac{L''_{i}}{L'_{i}}dz -\frac{\overline{L''_{i}}}{\overline{L'_{i}}} d\bar{z}\right)\\
+\frac{\sqrt{-1}}{2}\sum_{i=2}^{g}\int_{C_{i}}\log|L'_{i}|^{2}\frac{\overline{L''_{i}}}{\overline{L'_{i}}} d\bar{z} + 4\pi\sum_{i=2}^{g}\log|c(L_{i})|^{2},
\end{gather*}
where $\varphi$ is a solution to the Liouville equation on $\Omega$, and $c(L)$ is the coefficient $c$ of the fractional-linear transformation $L=\begin{pmatrix} a & b\\c& d\end{pmatrix}$. The Liouville action $S$ is independent of the specific choice of the fundamental domain $F$ constructed from the marked system of generators $L_1, \dots, L_g$, and is a single-valued function on the Schottky space $\mathfrak{S}_g$.
 
 The relationship between the holomorphic section $\sigma_{S}$ and the real-analytic section $\sigma_{F}$ of the bundle $\pi: \cP_{g}\to\frak{S}_{g}$, and the Liouville action and the Weil-Petersson metric is given by the following theorem of P. G. Zograf and the author \cite{ZT-Sch}.
\begin{theorem} \label{S-S-g} The Liouville action is a real-analytic function $S : \frak{S}_{g}\to\RR$ that satisfies the following properties:
\begin{align}
\del S & =2(\sigma_{F}-\sigma_{S})\label{1}\\
\intertext{and}
\delb(\sigma_{F}-\sigma_{S}) &=-\sqrt{-1}\,\omega_{WP}.\label{2}
\end{align}
Here $d=\del+\delb$ is the exterior derivative operator on the Schottky space $\frak{S}_{g}$. 
\end{theorem}
Using Theorem \ref{S-S-g}, N. V. Ivanov proved \cite{Ivanov} that the affine bundle $\pi: \cP_{g}\to\mathcal{M}_{g}$ admits no holomorphic sections; that is, $\cP_{g}\to\mathcal{M}_{g}$ is not isomorphic to any holomorphic vector bundle. Specifically, if $\sigma$ is a holomorphic section, then from \eqref{2} we obtain: $\omega_{WP}=\sqrt{-1}\,\delb(\sigma_{F}-\sigma)$, where $\sigma_{F}-\sigma\in\Omega^{1,0}(\mathcal{M}_{g})$. However, as shown in \cite{Ivanov}, the $(1,1)$-form $\omega_{WP}$ represents a non-zero class in the Dolbeault cohomology $H^{1,1}_{\delb}(\M_{g})$.

 \subsection{Reciprocity laws and character varieties}\label{proj3.4}
From the relation
\beeq\label{0-n-del}
\sum_{i=1}^{n-3}c_{i}dz_{i}=-\frac{1}{2\pi}\del S
\eenq
in Theorem \ref{S-0-n}, we immediately obtain that the accessory parameters, viewed as functions on the moduli space $\mathcal{M}_{0,n}$, satisfy the symmetry condition
\beeq\label{sym-ac}
\frac{\del c_{i}}{\del z_{j}}=\frac{\del c_{j}}{\del z_{i}},\qquad i,j=1,\dots n-3. 
\eenq
As shown in \cite{ZT-0}, these relations can be derived directly by using the connection to Eichler integrals. Specifically, consider the meromorphic automorphic form $k(\xi,\zeta)$ of weight 4 in both variables on $\HH\times\HH$:
$$k(\xi,\zeta)=\sum_{\gamma\in\Gamma}\frac{\gamma'(\xi)^{2}}{(\zeta-\gamma\xi)^{4}},$$
and let $K(z,w)$ denote its pushforward under the projection $\HH^{\ast}\times\HH^{\ast}\to\hat \CC\times\hat \CC$. As shown in \cite{ZT-0},
$$ \frac{\del c_{i}}{\del z_{j}}=-\Res_{w=z_{i}}\Res_{z=z_{j}}K(z,w);$$
thus, the relations \eqref{sym-ac} follow from the ``reciprocity law'' $K(z,w)=K(w,z)$, which itself follows from the obvious symmetry
$$k(\xi,\zeta)=k(\zeta,\xi).$$
  
  An analogue of the relation \eqref{sym-ac} for compact Riemann surfaces is the relation
$$\del(\sigma_{F}-\sigma_{S})=0,$$
which follows from Theorem \ref{S-S-g} and can be interpreted as a reciprocity law between Fuchsian and Schottky projective connections. C. McMullen \cite{McM} generalized this relation to quasi-Fuchsian projective connections.

Specifically, let $\sigma_{1}$ and $\sigma_{2}$ be holomorphic sections of the bundle $\pi:\cP_{g}\to T_{g}$ corresponding to the projective connections $\sigma_{qF}$ for fixed $Y_{1}$ and $Y_{2}$, respectively (see Example \ref{qF-ex}). Then, as proved in \cite{McM} using an analogue of the kernel $K(z,w)$, the relation
\beeq\label{qF-rec}
\del(\sigma_{1} - \sigma_{2})=0
\eenq
is the quasi-Fuchsian reciprocity law.
  
In the work of L.-P. Teo and the author \cite{Teo-LT}, the results of \cite{ZT-Sch, McM} were generalized to the case of quasi-Fuchsian and more general Kleinian groups. The Liouville action $S$ was defined, and it was shown that
$$2(\sigma_{F}-\sigma_{qF})=\del S,$$
which provides a direct proof of the quasi-Fuchsian reciprocity law \eqref{qF-rec}.  

Each holomorphic section $\sigma$ of the bundle $\pi: \cP_{g}\to T_{g}$ (for example, the quasi-Fuchsian section $\sigma_{qF}$) defines an
identification $\imath_{\sigma}: \cP_{g}\simeq T^{*}T_{g}$. A canonical symplectic form $\omega_{L}$—the Liouville form—is defined on the cotangent
bundle $T^{*}T_{g}$; its pullback $\imath^{*}_{\sigma}\omega_{L}$ under the map $\imath_{\sigma}$ is a holomorphic symplectic form on $\cP_{g}$. It is
natural to ask when two sections, $\sigma_{1}$ and $\sigma_{2}$ determine the same symplectic form.
It turns out (as is easily verified) that the condition $\del(\sigma_{1}-\sigma_{2})=0$ is sufficient for this. In particular, the quasi-Fuchsian reciprocity law
 \eqref{qF-rec} implies that the sections $\sigma_{qF}$ corresponding to different fixed values of $Y$ define the same symplectic form on $\cP_{g}$.
 
 Let $\K_{G}$ be the character variety for the Lie group $G=\mathrm{SL}(2,\CC)$.
Associated with each projective connection is a homomorphism from the fundamental group $\pi_{1}$ to the Lie group $G$, which is determined by the
developing map via formula \eqref{dev}. Thus, we have a monodromy map:
$$\mathscr{M\!o\!n}: \cP_{g}\to\K_{G}.$$
The pullback of the Goldman symplectic form under this map defines a symplectic form on $\cP_{g}$.
The following statement holds \cite{Kawai,T}.
\begin{theorem}  \label{7} The pullback of the Liouville symplectic form coincides with the pullback of the Goldman symplectic form:
$$i^{*}_{qF}(\omega_{L})=\mathscr{M\!o\!n}^{*}(\omega_{G}).$$
\end{theorem}
\begin{remark} An analogous result holds for the moduli space $\M=\M(n,0)$ of flat bundles \cite{LT-1}. Specifically, flat connections on stable vector 
bundles of rank $n$ and degree $0$ define an affine bundle $\pi: \cA\to\M$ over the cotangent bundle $T^{*}\M$.
The interesting question regarding the non-existence of holomorphic sections of the affine bundle $\pi: \cA\to\M$ remains 
open\footnote{It follows from the results of \cite{TZ} that the bundle of connections with constant central curvature over $\M(n,d)$—in the case 
when $n$ and $d$ are coprime—does not admit holomorphic sections.}. However, one can define a symplectic form on $\cA$ as the pullback 
of the Liouville symplectic form on $T^{*}\M$, using a compatible family of locally holomorphic sections of the bundle $\pi: \cA\to\M$. The analogue 
of Theorem \ref{7} is the statement that the symplectic form on $\cA$ obtained in this way coincides with the pullback of the Goldman symplectic 
form on the character variety $\K_{G}$ for the group $G=\SL(n,\CC)$ under the Riemann-Hilbert map (see \cite{LT-1} for details).
\end{remark}

\section{K\"{a}hler structures on the moduli of curves}\label{kahler}
Let $\mathcal{M}_{g,\sigma}$ be the moduli space of orbifolds—specifically, Riemann surfaces $X$ of genus $g$ and signature $\sigma$ with $\chi(\sigma) < 0$ (see Section \ref{moduli-curves})—and let $\mathcal{C}_{g,\sigma}$ be the universal curve defined by the projective flat morphism $\pi: \mathcal{C}_{g,\sigma} \to \mathcal{M}_{g,\sigma}$. More specifically, this is a holomorphic map whose fibers are the orbifolds corresponding to points in $\mathcal{M}_{g,\sigma}$.
Below, we describe three natural K\"{a}hler structures on this moduli space.

\subsection{Three metrics---analytic definition}\label{3-metrics}
We begin with the following simple observation: smooth, positive functions on the universal curve $\mathcal{C}_{g,\sigma}$ define Hermitian metrics on the moduli space $\M_{g,\sigma}$.
Indeed, if $f$ is such a function,
then, by analogy with formula \eqref{WP-orbi}, one can define an inner product on the tangent spaces:
$$\langle\mu_{1},\mu_{2}\rangle_{f}=\int_{X} f_{X}\mu_{1}\wedge\ast\mu_{2}=\int_{F} f_{X}(z)\mu_{1}(z)\overline{\mu_{2}(z)}\,\frac{dxdy}{y^{2}},$$
where $\mu_{1}, \mu_{2}\in T_{X}\mathcal{M}_{g,\sigma}\simeq\mathcal{H}^{-1,1}(X,TX)$, and $f_{X}$ is the restriction of the function $f$ to the orbifold $X=\Gamma\backslash\mathbb{H}^{*}$.
Thus, each such function $f$ defines a Hermitian metric on $\M_{g,\sigma}$.

Such functions $f$ can be readily constructed using the spectral theory of automorphic functions. Here, we shall only briefly touch upon this fascinating and profound subject and recall the definitions necessary for the sequel. The reader may find a detailed exposition in the monographs \cite{Venkov, H1} and the references therein.

Let $\frak{H}$ denote the Hilbert space of $\Gamma$-automorphic functions on $\HH$ that are square-integrable over the fundamental domain $F$ 
of the Fuchsian group $\Gamma$ with respect to the area form on $\HH$.
The Laplace operator associated with the Poincar\'{e} metric is given by the differential expression
$$\Delta=-y^{2}\left(\frac{\del^{2}}{\del x^{2}}+\frac{\del^{2}}{\del y^{2}}\right),$$
defined on the subspace of smooth functions. Its closure in $\frak{H}$ is a self-adjoint, non-negative operator; by a slight abuse of notation, 
we shall continue to denote it by $\Delta$. It is well-known that for all $\lambda\in\CC\setminus[0,\infty)$, the operator
$R_{\lambda}=(\Delta-\lambda I)^{-1}$—the resolvent of the Laplace operator $\Delta$—is well-defined as a bounded operator on $\frak{H}$. 
Moreover, $R_{\lambda}$ is an integral operator with kernel $G_{\lambda}(z,w)$, which is a $\Gamma$-automorphic function in the variables $z$ and 
$w$ and is smooth everywhere except on the diagonal $z=w$, where it has a weak singularity.

The values of the function $G_{\lambda}(z,w)$ on the fundamental domain $F$ of the group $\Gamma$, for a fixed $\lambda<0$ and a point
$w = z_0 \in F$, provide an example of such functions $f$. Indeed, it is well known that by setting $\lambda = s(1-s)$ and 
$G_{\lambda}(z,w) = G(z,w;s)$, for $\text{Re } s > 1$ we have the representation
$$G(z,w;s)=\sum_{\s\in\Gamma}Q(\s z,w;s),$$
where
$$Q(z,w;s)=\frac{1}{4\pi}\frac{\Gamma^{2}(s)}{\Gamma(2s)}(u(z,w)+1)^{-s}\,_2F_1\left(s,s;2s;\frac{1}{u+1}\right).$$
Here
$$u(z,w)=\frac{|z-w|^{2}}{4\text{Im } z\text{Im } w}$$
is an invariant of a pair of points in the Lobachevsky plane,
and $\,_2F_1(a,b,c;z)$ is the hypergeometric function. Using Euler's integral representation for the hypergeometric function, we obtain:
$$Q(z,w;s)=\frac{1}{4\pi}\int_{0}^{1}[t(1-t)]^{s-1}(t+u(z,w))^{-s}dt,$$
from which it follows that $Q(z,w;s) > 0$ and $G(z,w;s) > 0$ for $s > 1$.

Thus, a family of Hermitian metrics on the moduli space $\mathcal{M}_{g,\si}$ is defined:
\begin{equation}\label{w-s}
\langle\mu_{1},\mu_{2}\rangle_{w,s}=\int_{F} G(z,w;s)\mu_{1}(z)\overline{\mu_{2}(z)}\,\frac{dxdy}{y^{2}},
\end{equation}
where $w$ is fixed and $s>1$.

The resolvent $R_{\lambda}$ of the Laplace operator has a simple pole at $\lambda=0$ with a residue given by the orthogonal projection operator onto $\ker\Delta=\mathbb{C}$. Therefore, the Weil-Petersson metric (up to a constant) is the residue of the metric $\langle\cdot,\cdot\rangle_{w,s}$ at $s=1$! Thus, the Weil-Petersson metric $\langle\cdot,\cdot\rangle_{WP}$ is the first remarkable K\"{a}hler metric on the list.

The value $\lambda=-2$, corresponding to the point $s=2$, plays a special role for the integral kernel $G(z,w;s)$ of the Laplace operator's resolvent. Specifically, the Liouville equation
on $\mathbb{H}$,
$$\frac{\partial^{2}\varphi}{\partial z\partial\bar{z}}=\frac{1}{2}e^{\varphi}$$
has the solution $\varphi(z)=-2\log y$ and defines the Poincaré metric $e^{\varphi(z)}|dz|^{2}=|dz|^{2}/y^{2}$. On the other hand, since $(\Delta-\lambda I)R_{\lambda}=I$, where $I$ is the identity operator on $\mathfrak{H}$, the function $G(z,w; 2)$ satisfies the equation
$$y^{2}\frac{\partial^{2} G}{\partial z\partial\bar{z}}=\frac{1}{2}G,$$
for $z\neq w$,  which is the linearized Liouville equation at the solution $\varphi(z)=-2\log y$.

With every Fuchsian group of the first kind with signature $\sigma=(g;k,m_{1},\dots,m_{l})$ one associates the fixed points of the parabolic and elliptic generators. Therefore, it is natural to choose them as the fixed points $w$ for the metric \eqref{w-s} with $s=2$.

Specifically, let $x_{1},\dots, x_{k}\in\RR\cup\{\sqrt{-1}\,\infty\}$ be a complete set of inequivalent cusps of a Fuchsian group of the first kind $\Ga$. By conjugating the group $\Ga$ within $G=\PSL(2,\RR)$, it suffices to consider the cusp $\sqrt{-1}\,\infty$. To determine the value of $G(z,w;2)$ as $w\to \sqrt{-1}\,\infty$, one should use the asymptotic expansion valid for $\im w\to\infty$ and $\re s>1$:
$$G(z,w;s)=\frac{(\im w)^{1-s}}{2s-1}E(z,s)+O(e^{-2\pi \im w}),$$
where
$$E(z,s)=\sum_{\s\in\Ga_{\infty}\bk\Ga}(\im \s z)^{s}$$
is the Eisenstein-Maass series, which converges absolutely for $\re s>1$.

Thus, we find that the renormalized value of $G(z,w;2)$ at $w=\sqrt{-1}\,\infty$ is $E(z,2)$, which leads to the Hermitian metric on the Teichm\"{u}ller space $T_{g,\sigma}$
\begin{equation}\label{metric-cusp}
\langle\mu_{1},\mu_{2}\rangle_{\infty, cusp}=\int_{F}E(z,2)\mu_{1}(z)\overline{\mu_{2}(z)}\,\frac{dxdy}{y^{2}},
\end{equation}
introduced by P. G. Zograf and the author in \cite{TZ-88,TZ-91}. It is shown that for all cusps of the group $\Gamma$, the corresponding metrics \eqref{metric-cusp} are K\"{a}hler. Furthermore, the sum of these metrics over all inequivalent cusps defines a K\"{a}hler metric\footnote{Also the terminology Takhtajan-Zograf metric or TZ metric is used.} $\langle~,~\rangle_{cusp}$ and a symplectic form $\omega_{cusp}$ on the moduli space $\mathcal{M}_{g,\sigma}$. This is the second metric in the list of three K\"{a}hler metrics.

The integral in \eqref{metric-cusp} can be easily computed using the Fourier coefficients $a_{1}(n)$ and $a_{2}(n)$ of weight 4 cusp forms associated with harmonic Beltrami differentials. Specifically, setting $q_{1}(z)=y^{-2}\overline{\mu_{1}(z)}$ and $q_{2}(z)=y^{-2}\overline{\mu_{2}(z)}$, we obtain:
$$\int_{F}E(z,s)\mu_{1}(z)\overline{\mu_{2}(z)}\,\frac{dxdy}{y^{2}}=\frac{\Gamma(s+3)}{(4\pi)^{s+3}}L(s+3),$$
where
$$L(s)=\sum_{n=1}^{\infty}\frac{\overline{a_{1}(n)}a_{2}(n)}{n^{s}}$$
is the Rankin $L$-series of the cusp forms $q_{1}(z)$ and $q_{2}(z)$. Thus, up to inessential factors, the Weil-Petersson metric is the residue of the Rankin $L$-series at $s=4$, while the cusp metric is its value at $s=5$ (see \cite{TZ-91}).

Finally, suppose that the group $\Gamma$ contains elements of finite order, and let $z_1, \dots, z_l$ be the inequivalent fixed points of the elliptic elements of $\Gamma$. Then the Hermitian metrics on $T_{g,\sigma}$---introduced by P. G. Zograf and the author \cite{TZ-17} and defined by
$$\langle\mu_1, \mu_2\rangle_i = \int_F G(z, z_i; 2) \mu_1(z) \overline{\mu_2(z)} \, \frac{dxdy}{y^2}, \quad i=1, \dots, l,$$
are also K\"{a}hler. Their sums over all inequivalent fixed points of order $k$ define metrics $\langle \cdot, \cdot \rangle_{k, ell}$ and symplectic forms $\omega_{k,ell}$ on the moduli space $\mathcal{M}_{g,\sigma}$. These constitute he third type of K\"{a}hler metrics on the list.

The symplectic forms associated with these metrics appear in the local index theorem in Quillen form, which is the subject of Section \ref{Q-Deligne}. Here, we show how these metrics are defined in the language of algebraic geometry.

\subsection{Three metrics: an algebro-geometric description}\label{three-metrics-ag}
It turns out that these metrics admit a natural construction in terms of the so-called Deligne pairing \cite{Deligne}. Let us recall the relevant definitions.

Let $\pi: \cX\to \mathcal{B}$ be a projective flat morphism whose fibers are algebraic curves (a holomorphic family of compact Riemann surfaces of genus $g$). The Deligne pairing of holomorphic line bundles $L_{1}$ and $L_{2}$ on $\cX$ is defined as a line bundle $\la L_{1},L_{2}\ra$ on $\mathcal{B}$ whose divisor is the direct image under the projection $\pi$ of the intersection of the divisors\footnote{Of course, one should specify more precisely which intersection theory on $\cX$ is to be used.} of the bundles $L_{1}$ and $L_{2}$. Thus, for the Chern classes, we obtain:
\beeq\label{Deligne-Chern}
c_{1}(\la L_{1},L_{2}\ra)=\pi_{*}(c_{1}(L_{1})\cdot c_{1}(L_{2})).
\eenq

More precisely, the structure sheaf of the bundle $\langle L_{1}, L_{2} \rangle$ is defined via symbols $\langle \ell_{1}, \ell_{2} \rangle$, where $\ell_{i}$ are local sections of the bundles $L_{i}$ with non-intersecting divisors. The symbols $\langle \ell_{1}, \ell_{2} \rangle$ and $\langle \ell_{1}, f\ell_{2} \rangle$ (where $f$ is a meromorphic function on $\cX$) satisfy natural compatibility conditions (for precise definitions, see \cite{Deligne}).

If $L_{1}$ and $L_{2}$ are Hermitian line bundles with metrics $h_{1}$ and $h_{2}$, then the bundle $\langle L_{1}, L_{2} \rangle$ carries a natural metric $h_{D}$—the Deligne metric:
\beeq
\log\Vert \langle \ell_{1}, \ell_{2} \rangle\Vert_{h_{D}}^{2}=\int_{\cX/\mathcal{B}}\log\Vert \ell_{2}\Vert^{2}_{h_{2}}c_{1}(L_{1},h_{1})+\sum_{P\in \text{div}( \ell_{2})}\log\Vert \ell_{1}\Vert^{2}_{h_{1}}(P).
\eenq
Here, $c_{1}(L,h)=\dfrac{\sqrt{-1}}{2\pi}\bar\partial\partial \log h$ is the Chern form of the canonical connection on the line bundle $L$ with Hermitian metric $h$, which is a $(1,1)$-differential form on $\cX$. In this case, the formula \eqref{Deligne-Chern} remarkably transforms into an equality of $(1,1)$-forms on $\B$:
\beeq\label{Deligne-Chern-2}
c_{1}(\la L_{1},L_{2}\ra, h_{D})=\int_{\cX/\mathcal{B}}c_{1}(L_{1},h_{1})\cdot c_{1}(L_{2},h_{2}).
\eenq
 
 Let us now consider the universal curve $\pi:\mathcal{C}_{g}\to\M_{g}$. The relative tangent bundle $T_{\pi}\mathcal{C}_{g}$ is the kernel of the map $\pi_{*}: T\mathcal{C}_{g}\to T\mathcal{M}_{g}$; it is a line bundle on $\mathcal{C}_{g}$ whose fibers are tangent vectors to the fibers of the projection $\pi$. The relative dualizing sheaf $\omega_{\pi}$ of the morphism $\pi$ is the dual of the bundle $T_{\pi}\mathcal{C}_{g}$. A choice of hyperbolic metric on the fibers of the projection $\pi$ induces a Hermitian metric $h$ on the bundle $\omega_{\pi}$.
 
 S. Wolpert \cite{Wolpert} computed the Chern form of the Hermitian line bundle $(\omega_{\pi},h)$ on the universal curve $\mathcal{C}_{g}$ and proved the relation
\beeq\label{Wolpert-0}
\int_{\mathcal{C}_{g}/\M_{g}}c_{1}(\omega_{\pi},h)^{2}=\frac{1}{\pi^{2}}\omega_{WP}.
\eenq
Comparing this with formula \eqref{Deligne-Chern-2}, we find that the Weil-Petersson form $\omega_{WP}$ on $\M_{g}$ is the Chern form of the Deligne metric $h_{D}$ on the bundle
\begin{equation}\label{lambda-WP}
\lambda_{WP}=\la\omega_{\pi},\omega_{\pi}\ra.
\end{equation}
 
 Deligne's formalism and Wolpert's result generalize to the moduli spaces of curves with ordered marked points and to the moduli of orbifolds. Let us begin with curves with marked points and consider the morphism $\pi:\mathcal{C}_{g,n}\to\mathcal{M}_{g,n}$. As noted in Remark \ref{Orbi}, a hyperbolic metric with singularities at the marked points is introduced on the fibers. The marked points define $n$ sections $\mathscr{s}_{1},\dots, \mathscr{s}_{n}$ of the projection $\pi$; the corresponding divisors $\mathscr{s}_{i}(\mathcal{M}_{g,n})$ on $\mathcal{C}_{g,n}$ are disjoint. By a slight abuse of notation, we will continue to denote these divisors by $\mathscr{s}_{i}$ and the corresponding line bundles on $\mathcal{C}_{g,n}$ by $[\mathscr{s}_{i}]$. If $P_{1},\dots, P_{n}$ are the marked points on a surface $X$, then the restriction of the line bundle $[\mathscr{s}_{i}]$ to $X$ is the line bundle $\mathcal{O}_{X}(P_{i})$.
 
 Hyperbolic metrics on the fibers of the projection $\pi$ induce a ``good'' metric $h$ (in the sense of Mumford, see \cite{M-2})  on the bundle over $\mathcal{C}_{g,n}$:
\begin{equation}\label{omega-pi}
\omega_{\pi}(D)=\omega_{\pi}\otimes[D],\quad\text{where}\quad D=\mathscr{s}_{1}+\cdots + \mathscr{s}_{n}.
\end{equation}
From the calculation in \cite{Wolpert}, we obtain formula \eqref{Wolpert-0} almost immediately. Thus, the Weil-Petersson form on $\M_{g,n}$ is the Chern form of the Deligne metric $h_{D}$ on the bundle
\begin{equation}\label{WP-D}
\lambda_{WP}=\la\omega_{\pi}(D),\omega_{\pi}(D)\ra.
\end{equation}
 
 For the symplectic form $\omega_{cusp}$ associated with the cusp metric $\langle \cdot, \cdot \rangle_{cusp}$, one considers the line bundle
\begin{equation}\label{lambda-cusp}
\lambda_{cusp} = \langle \omega_{\pi}, [D] \rangle = \lambda_{1,cusp} \otimes \cdots \otimes \lambda_{n,cusp},
\end{equation}
where $\lambda_{i,cusp} = \langle \omega_{\pi}, [\mathscr{s}_{i}] \rangle$. In the case $n=1$, it is easy to show that the resulting line bundle is the relative dualizing sheaf for the projection $\mathcal{C}_{g} = \mathcal{M}_{g,1} \to \mathcal{M}_{g}$. Thus, the fiber of the line bundle $\lambda_{i,cusp}$ over a point in $\mathcal{M}_{g,n}$—representing a curve $X$ with marked points $P_{1}, \dots, P_{n}$—is the cotangent space to $X$ at the point $P_{i}$. The line bundle $\lambda_{i,cusp}$ carries a natural Hermitian metric $h_{i,cusp}$, defined as follows \cite{Wolpert-2}. In a neighborhood of $P_{i}$, there exists a unique (up to the action of $S^{1}$) local coordinate $q$ such that the hyperbolic metric on $X$ takes the form
$$ds^{2} = \frac{|dq|^{2}}{|q|^{2}\log^{2}|q|}.$$
 
 Indeed, by the uniformization theorem, $X \simeq \Gamma \backslash \mathbb{H}^*$; thus, if the marked point $P_i$ corresponds to the cusp 
 $\sqrt{-1} \infty$, then $q = e^{2\pi\sqrt{-1}z}$, where $z \in \mathbb{H}$. The Hermitian metric $h_{i, cusp}$ on the line bundle $\lambda_{i, cusp}$ 
 is defined by the condition that the vector $dq \in T^*_{P_i}X$ has a unit norm with respect to it. Then, for the metric $h_{cusp} = h_{1, cusp} \cdots h_{n,cusp}$ on the line bundle $\lambda_{cusp}$, it is straightforward to show \cite{Wolpert-2}, that
\begin{equation}\label{W-W}
c_{1}(\lambda_{cusp}, h_{cusp})=\frac{4}{3}\omega_{cusp}.
\end{equation}

For the case $n=1$, it was shown in \cite{TZ-91} that the first Chern class of the relative dualizing sheaf of the projection $\pi: \mathcal{C}_g \to \mathcal{M}_g$ is $\frac{4}{3}[\omega_{cusp}] \in H^2(\mathcal{C}_g, \mathbb{R})$.
 \begin{remark} \label{Weng}
We note that the work \cite{Wolpert-2} was preceded by that of L. Weng \cite{Weng}. Specifically, by defining a Hermitian metric on the line bundle $[D]=[\mathscr{s}_{1}+\cdots + \mathscr{s}_{n}]$ using the Arakelov-Green function of a compact Riemann surface $X$, defining a Hermitian metric on the line bundle $[D]$ using the Green function of a singular hyperbolic metric on $X$, and introducing a Hermitian metric on the line bundle $\omega_{\pi}$ via relation \eqref{omega-pi}, the paper \cite{Weng} demonstrated\footnote{The corresponding calculation in \cite{Weng} utilizes the main result of \cite{TZ-91}—the local index theorem for Riemann surfaces with marked points; see Section \ref{Q-Deligne} below.} the validity of formula \eqref{W-W} for the Deligne metric on the line bundle $\lambda_{cusp}$.
The thoughtful reader is invited to prove
that the Deligne metric on the line bundle $\lambda_{cusp}$ coincides with the metric $h_{cusp}$.
\end{remark}
All the arguments presented above generalize to the case of the moduli space $\mathcal{B}=\mathcal{M}_{g,\sigma}$ of orbifolds $X$ of signature $\sigma=(g,k,m_{1},\dots,m_{l})$ with $\chi(\sigma)<0$ and the universal curve $\cX=\mathcal{C}_{g,\sigma}$, provided that the fibration $\pi:\mathcal{C}_{g,\sigma}\to\mathcal{M}_{g,\sigma}$ is understood in the orbifold sense and $\mathbb{Q}$-divisors are used (see, for example, \cite{FIM, Shumacher, Shimura} and the references therein). Thus, the analogue of the divisor $D$ in formula \eqref{omega-pi} is the $\mathbb{Q}$-divisor
\begin{equation}\label{d-sigma}
D_{\sigma}=\mathscr{s}_{1}+\cdots + \mathscr{s}_{k}+\left(1-\frac{1}{m_{1}}\right)\mathscr{s}_{k+1}+\cdots + \left(1-\frac{1}{m_{l}}\right) \mathscr{s}_{k+l},
\end{equation}
where $\mathscr{s}_{k+1},\dots,\mathscr{s}_{k+l}$ are the sections of the fibration $\pi$ corresponding to the marked points of multiplicities $m_{1},\dots,m_{l}$.
In this setting, $\lambda_{WP}=\langle\omega_{\pi}(D_{\sigma}),\omega_{\pi}(D_{\sigma})\rangle$, and formula \eqref{Wolpert-0} for this case is proved in \cite{Shumacher}.

The metric on the $\mathbb{Q}$-line bundles $\lambda_{m,\ell}$ is defined analogously to the metric $h_{cusp}$  on the bundle $\lambda_{cusp}$.
Specifically, let $Q_i$ be a fixed point of an elliptic element of order $m$, and let $\ell_m$ be the number of inequivalent fixed points of order $m$. 
The fiber of the bundle $\lambda_{m,\ell} \to \mathcal{M}_{g,\sigma}$ over a Riemann surface $X$ of genus $g$ and signature $\sigma$ is the 
tensor product of the cotangent spaces $T^{*}_{Q_1}X \otimes \cdots \otimes T^{*}_{Q_{\ell_m}}X$, taken over all points of order $m$. In a neighborhood 
of each such point $Q$, there exists a unique (up to the action of $S^1$) local coordinate $\zeta$ in which the hyperbolic metric takes the form
$$ds^{2}=\frac{4}{m^{2}}\frac{|\zeta|^{\frac{2}{m}}}{|\zeta|^{2}(1-|\zeta|^{\frac{2}{m}})^{2}}|d\zeta|^{2}.$$
Indeed, using the conformal Euclidean model of the Lobachevsky plane—the interior of the unit disk $\mathbb{D}=\{z\in\mathbb{C}: |z|<1\}$—
and assuming that the point $Q$ corresponds to $0 \in \mathbb{D}$ (a fixed point of a rotation by the angle $2\pi/m$), we obtain $\zeta=z^m$, 
where $z \in \mathbb{D}$.

The Hermitian metric $h_{m,\ell}$ on the bundle $\lambda_{m,\ell}$ is defined by the condition that the vector $d\zeta_{1}\otimes\cdots\otimes d\zeta_{\ell_m}$ has unit norm. The reader is invited to prove that the Chern form of this metric is proportional to the symplectic form $\omega_{m,\ell}$ and determine the corresponding coefficient.
\section{Local index theorem and Deligne isomorphism}\label{Q-Deligne}
Let $\pi: \cX \to \B$ be a holomorphic family (more precisely, a proper morphism), $\cE \to \cX$ a holomorphic vector bundle, 
and $\mathcal{E}$ the sheaf of sections of the bundle $\cE$ on $\cX$.
The Grothendieck-Riemann-Roch theorem is the statement (in $K$-theory on $\B$) that
$$\ch(\pi_{!}\mathcal{E})=\pi_{*}(\ch\cE \cdot \mathrm{td}\,T_{\pi}\cX),$$
where $\pi_{!}: K_{0}(\cX) \to K_{0}(\B)$ is the alternating sum of the higher direct images of the sheaf $\mathcal{E}$, $\ch$ is the Chern character, and $\mathrm{td}$ is the Todd class
of the relative tangent bundle.

Let us now assume that the fibers $X_{b}=\pi^{-1}(b)$ of the projection $\pi$ are compact Riemann surfaces of genus $g$, and that the restrictions 
of the bundle $\cE$ to the fibers are vector bundles $E_{b}\to X_{b}$ such that $H^{1}(X_{b},E_{b})=0$. Then, by Serre duality, 
$\mathrm{coker}\,\delb=\{0\}$, where $\delb$ denotes the $\delb$-operator on the bundle $E_{b}$. Therefore, the index of the family of $\delb$-operators 
is identified with the holomorphic vector bundle $\ker\delb$ over $\B$. In this case, the Atiyah-Singer index theorem for the family of 
$\delb$-operators on the bundle $\cE$ follows from the Grothendieck-Riemann-Roch theorem:
\begin{equation}\label{AS}
\ch(\mathrm{ind}\,\delb )=\pi_{*}(\ch\cE\cdot\mathrm{td}\,T_{\pi}\cX). 
\end{equation}
  \subsection{Local index theorem in Quillen's form}\label{local-Q}
In his seminal paper \cite{Quillen}, Quillen considered an important infinite-dimensional case where $\B$ is the space $\cC$ of Cauchy-Riemann
 operators on a vector bundle $E$ of rank $n$ and degree $d$ over a fixed compact Riemann surface $X$ (see Section \ref{moduli-vb}), and 
 $\cX=X\times\B$ is a trivial family with projection $\pi:\cX\to\B$. The bundle $\cE\to\cX$ is the universal bundle; the restriction of $\cE$ to the 
 fiber over $X\times\{\delb_{B}\}$, where $B\in\B$, is the holomorphic vector bundle $\bm{E}=(E,\delb_{B})$ on $X$ introduced in Section 
 \ref{moduli-vb}. Although in this case $\mathrm{ind}\,\delb=\ker\delb -\mathrm{coker}\,\delb$ (where $\delb=\delb_{B}$) is a virtual bundle over $\B$, 
 its determinant $\det\mathrm{ind}\,\delb$ is a holomorphic line bundle over $\B$ with fibers\footnote{In \cite{Quillen}, the bundle 
 $(\Lambda^{\text{max}}\ker\delb)^{*}\otimes\Lambda^{\text{max}}\mathrm{coker}\,\delb$ is used as $\det\mathrm{ind}\,\delb$.}: 
  
\begin{equation}\label{det-fiber}
 \Lambda^{\text{max}}\ker\delb\otimes(\Lambda^{\text{max}}\mathrm{coker}\,\delb)^{*}.
 \end{equation}
 
 A Hermitian metric on the surface $X$ and a Hermitian metric $h$ on the bundle $E$ determine a Hodge operator and $L^2$-metrics on 
 the vector spaces $\ker\bar{\partial}$ and $\mathrm{coker}\,\bar{\partial}$. Since the dimensions of these spaces can vary, the induced $L^2$-metric 
 on the determinant bundle $\det\mathrm{ind}\,\bar{\partial}$ is not smooth. However, as shown by Quillen, if one modifies the $L^2$-metric on 
 the fibers \eqref{det-fiber} using the zeta-regularized determinant of the Laplacian $\Delta_{B}=-\star\bar{\partial}_{B}\star\bar{\partial}_{B}$, one 
 obtains a smooth metric on the bundle $\det\mathrm{ind}\,\bar{\partial}$:
\begin{equation}\label{metric-Q}
\Vert\cdot\Vert_{Q}^{2}=\frac{\Vert\cdot\Vert^{2}_{L^{2}}}{\det\Delta},
\end{equation}
which is known as the Quillen metric.

As discussed in Section \ref{moduli-vb}, the space $\mathcal{B}$ is an affine space over the vector space $\mathcal{A}^{0,1}(X,\End E)$. 
The Hodge operator
$$\star: \Omega^{0,1}(X,\End E)\to \Omega^{1,0}(X,\End E)$$
defines an inner product on $\Omega^{0,1}(X,\End E)$:
$$\langle A_{1},A_{2}\rangle=\int_{X}\tr(A_{1}\wedge \star A_{2}),\quad A_{1}, A_{2}\in \Omega^{0,1}(X,\End E),$$
and determines a symplectic form $\Omega$ on $\mathcal{B}$—a $(1,1)$-form
$$\Omega(A_{1},A_{2})=\frac{\sqrt{-1}}{2}\langle A_{1},A_{2}\rangle.$$
Remarkably, the symplectic form $\Omega$ is related to the curvature form of the canonical connection associated with the Quillen metric 
on the determinant line bundle $\det\mathrm{ind}\,\bar{\partial}$.
 \begin{theorem}[Quillen] \label{Q-Thm} For $(1,1)$-forms on $\B$, the following equality holds:
$$c_{1}(\det\mathrm{ind}\,\delb, \Vert\cdot\Vert^{2}_{\text{Q}})=-\frac{1}{2\pi^{2}}\Omega.$$
\end{theorem}
The metric $h$ on the bundle $E$ induces a Hermitian metric $h_{\cE}$ on the bundle $\cE$, defined by the condition that its restriction to the fiber 
over $X\times \{B\}$—the bundle $\bm{E}=(E,\delb_{B})$—coincides with the Hermitian metric $f^{*}hf$, where $f$ satisfies \eqref{delb-s}. 
Let $F_{\cE}$ denote the curvature form of the canonical connection on the Hermitian bundle $\cE$—a $(1,1)$-form on $X\times\B$ with values in 
$\End\cE$. Using equation \eqref{delb-s}, it is easy to show that the restriction of $F_{\cE}$ to $\{x\}\times\B$ vanishes, and also that
$$\int_{X}\tr F_{\cE}^{2}=4\Omega.$$
It follows that the Quillen theorem can be expressed as an equality of $(1,1)$-forms on the infinite-dimensional affine manifold $\B$ of 
Cauchy-Riemann operators on the bundle $E$:
\begin{equation}\label{Q-AS}
c_{1}(\det\mathrm{ind}\,\delb, \Vert~\Vert^{2}_{Q})=\pi_{*}((\ch(\cE,h_{\cE})\wedge\mathrm{td}\, T_{\pi}\cX)_{2,2}). 
\end{equation}
Comparing this with formula \eqref{AS}, we conclude that in the example under consideration, the local Atiyah-Singer index theorem for the 
first Chern form in the Quillen metric holds as a pointwise equality of differential forms on $\B$.

In the series of papers \cite{BGS-1,BGS-2,BGS-3}, J.-M. Bismut, H. Gillet, and C. Soul\'{e} generalized Quillen's approach to the case of a 
proper holomorphic map $\pi:\cX\to\B$ between complex manifolds and a holomorphic vector bundle $\cE\to\cX$. In particular, assuming that a 
K\"{a}hler metric varying smoothly along $\B$ is given on the fibers of the projection $\pi$, the authors of \cite{BGS-3} defined a Quillen metric on 
the determinant bundle $\det R\pi_{*}\cE\to\B$ of the direct image of the bundle $\cE$ and proved an analogue of formula \eqref{Q-AS}.

Let $\B=\M_{g}$ be the moduli space of curves $X$ of genus $g>1$, let $\cX=\mathcal{C}_{g}$ the universal curve, and let $\cE$ the bundle 
$\omega_{\pi}^{\otimes n}$, where $\omega_{\pi}$ is the relative dualizing sheaf of the projection $\pi:\mathcal{C}_{g}\to \M_{g}$. In this important 
special case, the local index theorem in Quillen's form was obtained by P. G. Zograf and the author \cite{ZT-00} using the analytic theory of 
Teichm\"{u}ller spaces. Specifically, the hyperbolic metric on the fibers of the projection $\pi$—the Riemann surfaces $X$—determines 
a Hermitian metric on the bundle $\omega_{\pi}^{\otimes n}$ and Laplace operators $\Delta_{n}=-\star\bar{\partial}_{n}\star\bar{\partial}_{n}$ 
acting on $L^{2}$-sections of the bundle $K_{X}^{n}$.
For any integer $n$, a virtual bundle $\Lambda_{n}=\pi_{!}\omega^{\otimes n}_{\pi}$ is defined over $\mathcal{M}_{g}$; we have 
$\Lambda_{n} =\mathrm{ind}\,\bar{\partial}_{n}$, and for $n\geq 1$ this is the vector bundle $\ker\bar{\partial}_{n}$ with fibers 
$H^{0}(X,K^{n}_{X})$ (the bundle $\Lambda_{1}$ is called the Hodge bundle).
Its determinant $\lambda_{n}=\det\Lambda_{n}$ is a line bundle over $\mathcal{M}_{g}$ whose fibers are given by
$$\Lambda^{\max}H^{0}(X,K_{X}^{n})\otimes\Lambda^{\max}H^{1}(X,K^{n}_{X})^{*}.$$
As shown in \cite{ZT-00},
\begin{equation}\label{LIT-1}
c_{1}(\lambda_{n},\Vert\cdot\Vert_{n,Q}^{2})=\frac{6n^{2}-6n+1}{12\pi^{2}}\omega_{WP},
\end{equation}
and using \eqref{Wolpert-0}, it is straightforward to rewrite this formula\footnote{In the physics literature, the relation \eqref{LIT-1} is 
known as the Belavin-Knizhnik theorem.} in the form \eqref{Q-AS}.

Furthermore, in the work of P. G. Zograf and the author \cite{ZT-0}, a local index theorem in Quillen form was proved for a family of curves $X$ of 
genus $g$ with $N$ marked points $P_{1}, \dots, P_{N}$ satisfying the condition $2g-2+N>0$, where $\mathcal{B}=\mathcal{M}_{g,N}$ and 
$\cX=\mathcal{C}_{g,N}$ is the universal curve. The analogue of the bundle $\omega^{\otimes n}_{\pi}$ is the following bundle 
on $\mathcal{C}_{g,N}$:
\begin{equation}\label{E-cusp}
\cE_{n}=\begin{cases}
\omega^{\otimes n}_{\pi}((n-1)D), & n\geq 1;\\
\omega_{\pi}(D)^{\otimes n}, & n\leq 0.
\end{cases}
\end{equation}
where $D=\mathscr{s}_{1}+\cdots + \mathscr{s}_{N}$ (see Section \ref{three-metrics-ag}), and $\Lambda_{n}=\pi_{!}\cE_{n}$. We have 
$\Lambda_{n}=\mathrm{ind}\,\bar{\partial}_{n}$. For $n\geq 1$ this is the vector bundle $\ker\bar{\partial}_{n}$ on $\mathcal{M}_{g,N}$ with 
fibers $H^{0}(X,K^{n}_{X}((n-1) D_{X}))$, where $D_{X}=P_{1}+\cdots+P_{N}$ is the restriction of the divisor $D$ to $X$. The Fuchsian uniformization 
$X \simeq \Gamma \backslash \mathbb{H}^*$ of a curve with marked points determines a natural isomorphism between the vector space 
$H^0(X, K_X^n((n-1)D_X))$ and the space of cusp forms of weight $2n$ for the group $\Gamma$. The determinant 
$\lambda_n = \det \Lambda_n$ of the virtual bundle $\Lambda_n$ is a line bundle over $\mathcal{M}_{g,N}$ with fibers
$$\Lambda^{\max}H^0(X, K_X^n((n-1)D_X)) \otimes \Lambda^{\max}H^1(X, K_X^n((n-1)D_X))^*.$$
By Serre duality, we immediately obtain that $\lambda_n \simeq \lambda_{1-n}$.

However, in this case, the naive definition of the regularized determinant of the Laplace operator $\Delta_{n}$ via the zeta function cannot be 
used to define the Quillen metric \eqref{metric-Q}. Specifically, since the hyperbolic metric on $X$ is singular at the marked points 
$P_{1},\dots, P_{N}$ (see Remark \ref{Orbi}), the Laplace operator $\Delta_{n}$ acting on $L^{2}$-sections of the bundle $K^{n}_{X}$ has 
an $N$-fold absolutely continuous spectrum. As demonstrated by A. B. Venkov, V. L. Kalinin, and L. D. Faddeev \cite{BKF}, 
the regularized determinant of the Laplace operator $\Delta_{n}$ in this situation should be defined using M. G. Krein's spectral shift function and 
the Selberg trace formula. Thus, for $n\geq 1$, we obtain:
\begin{equation}\label{det-n-1}
\det\Delta_{n}=\begin{cases} c_{n}Z(n),& n\geq 2,\\
c_{1}Z'(1),& n=1,\end{cases}
\end{equation}
where $Z(s)$ is the Selberg zeta function of the Fuchsian group $\Gamma$ uniformizing the curve $X$ with marked points, and 
the constants $c_n$ depend only on $g$ and $N$ (for a detailed derivation of formula \eqref{det-n-1}, see \cite{Teo}).
By Serre duality, we have $\det\Delta_{n}=\det\Delta_{1-n}$ for $n\leq 0$. As shown in \cite{ZT-0}, the local index theorem for curves with 
marked points takes the form:
\begin{equation}\label{LIT-2}
c_{1}(\lambda_{n},\Vert\cdot\Vert_{n,Q}^{2})=\frac{6n^{2}-6n+1}{12\pi^{2}}\omega_{WP} - \frac{1}{9}\omega_{cusp},
\end{equation}
where the Quillen metric is defined by formula \eqref{metric-Q} using the hyperbolic metric on the fibers of the projection 
$\pi: \mathcal{C}_{g,N}\to\M_{g,N}$ and formula \eqref{det-n-1}.

Finally, \cite{TZ-17}  P. G. Zograf and the author considered the general case where $\mathcal{M} = \mathcal{M}_{g,\sigma}$ is the 
moduli space of orbifolds $X$ of genus $g$ and signature $\sigma=(g;k,m_{1},\dots,m_{l})$ with $\chi(\sigma)<0$, and 
$\cX=\mathcal{C}_{g,\sigma}$ is the universal curve defined by the projective flat morphism 
$\pi:\mathcal{C}_{g,\sigma}\to\mathcal{M}_{g,\sigma}$. The analogue of the bundle $\cE_{n}$ is the bundle $\cE_{n}(\sigma)$ 
defined by formula \eqref{E-cusp}, where the divisor $D$ is replaced by the $\mathbb{Q}$-divisor $D_{\sigma}$ given by formula \eqref{d-sigma}. 
As in the previous case, $\Lambda_{n}=\mathrm{ind}\,\bar{\partial}_{n}$. For $n\geq 1$ this is the vector bundle $\ker\bar{\partial}_{n}$ 
over $\mathcal{M}_{g,\sigma}$ with fibers $H^{0}(X,K^{n}_{X}((n-1) D_{\sigma}|_{X})$, where
$$D_{\sigma}|_{X}=P_{1}+\cdots+P_{k}+\left(1-\frac{1}{m_{1}}\right)Q_{1} +\cdots + \left(1-\frac{1}{m_{l}}\right)Q_{l}$$
is the restriction of the $\mathbb{Q}$-divisor $D_{\sigma}$ to $X$. As is well known (see \cite{Shimura}), the vector space 
$H^{0}(X,K^{n}_{X}((n-1) D_{\si}|_{X}))$ is naturally isomorphic to the space of cusp forms of weight $2n$ for the Fuchsian group $\Gamma$. 
The determinant $\lambda_{n}=\det\Lambda_{n}$ is a line bundle on $\M_{g,\si}$ with fibers 
$\Lambda^{\text{max}}H^{0}(X,K^{n}_{X}((n-1) D_{\si}|_{X}))$ for $n\geq 1$, and by Serre duality $\lambda_{n}=\lambda_{1-n}$.

In the paper \cite{TZ-17} (see also the correction \cite{TZ-24}), the following result was proved\footnote{P. G. Zograf and the author express their deep gratitude to Lee-Peng Teo, who pointed out that a term involving the first Bernoulli polynomial $B_{1}(x)$ was missing from the main formula in \cite{TZ-17} and proposed an independent derivation of it in \cite{Teo-24}.}.

\begin{theorem}\label{TZ-index-general} \label{TZ-gen} The following formula holds for the first Chern form of the Quillen metric on the determinant line bundle $\lambda_{n}\to\M_{{g,\si}}$, where $n\geq 1$:
\begin{gather*}
c_{1}(\lambda_{n},\Vert\cdot\Vert_{n,\text{Q}}^{2})=\frac{6n^{2}-6n+1}{12\pi^{2}}\omega_{\mathrm{WP}}-\frac{1}{9}\omega_{cusp}\\
+\frac{1}{\pi}\sum_{i=1}^{l}\left(  (2n-2)\left(B_{1}\left(\left\{\frac{n-1}{m_{i}}\right\}\right)+\frac{1}{2m_{i}}\right)-m_{i}\left(B_{2}\left(\left\{\frac{n-1}{m_{i}}\right\}\right)-\frac{1}{6m_{i}^{2}}\right)\right)\omega_{i,ell}. 
\end{gather*}
Here $B_{1}(x)=x-\frac{1}{2}$ and $B_{2}(x)=x^{2} - x + \frac{1}{6}$ are Bernoulli polynomials, and $\{x\}$ is the fractional part of the real number $x$. 
\end{theorem}
 \subsection{Deligne's isomorphism}\label{Del-ISO}
 In \cite{Deligne}, P. Deligne, drew on results from \cite{Quillen, BGS-3} to establish the following metric analogue of the 
 Grothendieck-Riemann-Roch isomorphism. Specifically, consider a holomorphic flat family $\pi: \cX \to \B$ of smooth curves of genus $g$ 
 equipped with a smooth metric $\tau$ on the fibers, and a holomorphic line bundle $\cL \to \cX$ equipped with a Hermitian metric $h$. The 
 metric $\tau$ induces a Hermitian metric on $\omega_{\pi}$, while the metrics $h$ and $\tau$ determine a Laplace operator $\Delta$ acting on 
 sections of the bundle $\cL$ restricted to the fibers of the projection $\pi$.
  
 Thus, the Grothendieck–Mumford determinant of the bundle $\cL$—the bundle $\lambda(\cL)=\det\pi_{!}\cL$ over $\B$—is equipped with the 
 Quillen metric, while the bundles $\la\cL,\cL\otimes\omega_{\pi}^{-1}\ra$ and $\la\omega_{\pi}, \omega_{\pi}\ra$ are equipped with Deligne metrics. 
 The Deligne isomorphism is the following canonical isomorphism of Hermitian bundles:
\begin{equation}\label{D-iso}
\lambda(\cL)^{\otimes 12}\simeq e^{c(g)}\cdot\la\cL,\cL\otimes\omega^{-1}_{\pi}\ra^{\otimes 6}\otimes\la\omega_{\pi},\omega_{\pi}\ra,
\end{equation}
where
$$c(g)=(2g-2)\left(\frac{\zeta'(-1)}{\zeta(-1)} + \frac{1}{2}\right)$$
is the so-called Deligne–Faltings constant, calculated in the general case in \cite{G-S}.
 
 In the special case where $\B=\M_{g}$, $\cX=\mathcal{C}_{g}$, and $\cL=\omega_{\pi}^{\otimes n}$, the isomorphism \eqref{D-iso} takes the form
$$\lambda_{n}^{\otimes 12}\simeq e^{c(g)}\lambda_{WP}^{\otimes(6n^{2}-6n+1)},$$
where we have used the definition \eqref{lambda-WP} of the line bundle $\lambda_{WP}$. This isomorphism, without the precise definition 
of the constant $c(g)$, follows directly from the local index theorem, specifically the equality \eqref{LIT-1}.

Indeed, let $(L, h)$ be a Hermitian line bundle over $\mathcal{M}_g$ with a vanishing first Chern form; that is,
$$c_1(L, h) = 0.$$
As is well known \cite{Arbarello-C}, $\text{Pic}(\mathcal{M}_g) = \mathbb{Z}$, implying that the bundle $L \to \mathcal{M}_g$ admits a non-vanishing section 
$s$. The vanishing of the first Chern form means $\partial\bar{\partial}\log\|s\|^2 = 0$, which implies that $\log\|s\|^2$ is a 
pluriharmonic function on $\mathcal{M}_g$. It follows that if $g \geq 3$, then $\|s\|^2$ is a constant. To see this, note $\vartheta = \partial\log\|s\|^2$ is 
a holomorphic 1-form on $\mathcal{M}_g$. Furthermore, Mumford's theorem \cite{M-1} states that 
$H^1(\mathcal{M}_g, \mathbb{C}) = 0$ for $g \geq 2$, so $\vartheta = df$ with $\bar{\partial}f = 0$. Thus, $f$ is a holomorphic function on $\mathcal{M}_g$, which 
is constant for $g \geq 3$ (see \cite{ACH-II}).
Therefore, $\|s\|^2$ is a constant, which is equal to the ratio of the Quillen and Deligne metrics.
  
 Therefore, for $g\geq 3$, the section $s$ defines, up to a constant, a metric isomorphism:
$$\lambda^{-\otimes 12}_{n}\otimes\lambda_{WP}^{\otimes(6n^{2}-6n+1)}\simeq \mathcal{O}_{\M_{g}}.$$
This constant can be calculated by considering the asymptotic behaviour of the Quillen and Deligne metrics on degenerate Riemann surfaces.

Similarly, from \eqref{LIT-1} we obtain the Mumford metric isomorphism:
$$\lambda_{n}\simeq \lambda^{\otimes(6n^{2}-6n+1)}_{1}.$$
 
 Let us now consider the family of curves with marked points and the projection $\pi : \M_{g,N}\to\mathcal{C}_{g,N}$. In this case, the Picard group 
 of the orbifold $\M_{g,N}$ (the moduli stack) has rank $N+1$. Furthermore, the question of the existence of non-constant pluriharmonic functions 
 on $\M_{g,N}$ remains open\footnote{There are no non-constant holomorphic functions on $\M_{g,1}$ and $\M_{g,2}$ for $g\geq 3$.}. Therefore, 
 we cannot directly assert that the quotient of the product of the Quillen metric and the vertex metric by the Deligne metric is a constant.
Nevertheless, it is straightforward to prove the following statement.
\begin{proposition} \label{2-p} There exists a metric isomorphism (up to a constant)
\begin{equation}\label{TZ-isom}
\lambda_{n}^{\otimes 12}\simeq \lambda_{WP}^{\otimes(6n^{2}-6n+1)}\otimes\lambda^{-1}_{cusp}
\end{equation}
of line bundles over $\M_{g,N}$.
\end{proposition}
 \begin{proof} From the local index theorem—formula \eqref{LIT-2}—we immediately see that it suffices to prove the following statement: if $(L,h)$ is 
 a Hermitian line bundle over $\M_{g,N}$ satisfying $c_{1}(L,h)=0$, then there exists a metric isomorphism $(L,h)\simeq (\mathcal{O}_{\M_{g,N}},1)$.

Indeed, let $\{U_{\al}\}_{\al\in A}$ be an open covering of $\M_{g,N}$ by simply connected sets $U_{\al}$, let 
$g_{\al\beta}\in\mathcal{O}^{*}(U_{\al}\cap U_{\beta})$ be the transition functions of the bundle $L$, and let the functions 
$h_{\al}: U_{\al}\to\RR_{>0}$ define the metric $h$ on $L$, such that
$$h_{\beta}=\vert g_{\al\beta}\vert^{2}h_{\al}\quad\text{on}\quad U_{\al}\cap U_{\beta}.$$
The condition $c_{1}(L,h)=0$ implies that on $U_{\al}$
$$\del\delb\log h_{\al}=0,$$
so the functions $\log h_{\al}$ are pluriharmonic. Since $U_{\al}$ are simply connected, we have $h_{\al}=|f_{\al}|^{2}$ for some
$f_{\al}\in\mathcal{O}^{*}(U_{\al})$. Thus, on $U_{\alpha} \cap U_{\beta}$, we 
have
$$\left|g_{\alpha\beta}\frac{f_{\alpha}}{f_{\beta}}\right|^{2}=1,$$
so, assuming that the intersections $U_{\alpha} \cap U_{\beta}$ are connected, we obtain\footnote{This holds for any Hermitian line bundle $L \to M$ with 
the condition $c_{1}(L,h)=0$ for an arbitrary complex manifold $M$.} that there exist constants $c_{\alpha\beta} \in \mathbb{C}$ of modulus 1 such that
$$g_{\alpha\beta}\frac{f_{\alpha}}{f_{\beta}}=c_{\alpha\beta}\quad\text{on}\quad U_{\alpha} \cap U_{\beta}.$$
 Furthermore, as proved in \cite{Arbarello-C}, the Picard group $\text{Pic}(\mathcal{M}_{g,N})$—where $\mathcal{M}_{g,N}$ is viewed as a moduli 
 stack and $g\geq 3$—is freely generated by the Hodge bundle $\lambda_{1}$ and the tautological bundles $\psi_{1}=\mathscr{s}_{1}^{*}\omega_{\pi},\dots,\psi_{N}=\mathscr{s}_{N}^{*}\omega_{\pi}$. (The sections $\mathscr{s}_{i}$ of the projection $\pi:\mathcal{C}_{g,N}\to\mathcal{M}_{g,N}$ 
 were introduced in Section \ref{three-metrics-ag}.) Therefore, $L$ is isomorphic to the trivial bundle and possesses a non-vanishing section $s$, meaning that
$$c_{\al\beta}=\frac{s_{\al}}{s_{\beta}}.$$
This yields a metric isomorphism between the bundles $(L,h)$ and $(\mathcal{O}_{\M_{g,N}},1)$ that maps a section $l=\{l_{\al}\}$ of the bundle $L$ 
to the section $\{l_{\al}f_{\al}/s_{\al}\}$ of the bundle $\mathcal{O}_{\M_{g,N}}$.
\end{proof}
A generalization of the Deligne isomorphism \eqref{D-iso} to the case where $\B=\M_{g,N}$, $\cX=\mathcal{C}_{g,N}$, and $\cL=\cE_{n}$ according 
to the formula \eqref{E-cusp}, was given in the work of L. Weng \cite{Weng}, already mentioned in Remark \ref{Weng}. Namely, as shown 
in \cite{Weng},
\begin{equation}\label{Weng-formula}
\la\omega_{\pi}(D),[D]\ra\simeq \mathcal{O}_{\M_{g,N}},
\end{equation}
therefore, using \eqref{WP-D}, we get
\begin{align*}
\la\cL,\cL\otimes\omega^{-1}_{\pi}\ra&= \la\omega_{\pi}(D)^{\otimes n}\otimes[D]^{-1},\omega_{\pi}(D)^{\otimes(n-1)}\ra\simeq\lambda^{\otimes n(n-1)}_{WP}.
\end{align*}
Using the definition in \eqref{lambda-cusp}, we also have
\begin{gather*}
\la\omega_{\pi},\omega_{\pi}\ra=\la\omega_{\pi}(D),\omega_{\pi}(D)\ra\otimes\la[D]^{-1},\omega_{\pi}(D)\ra\otimes\la\omega_{\pi},[D]^{-1}\ra\\
\simeq\lambda_{WP}\otimes\lambda_{cusp}^{-1},
\end{gather*}
Consequently, 
$$\la\cL,\cL\otimes\omega^{-1}_{\pi}\ra^{\otimes 6}\otimes\la\omega_{\pi},\omega_{\pi}\ra\simeq \lambda_{WP}^{\otimes(6n^{2}-6n+1)}\otimes\lambda^{-1}_{cusp}.$$
Using natural metrics on the bundles $K_{X}$, $K_{X}(P_{1}+\cdots+P_{N})$, and $\mathcal{O}(P_{i})$ over a compact Riemann surface $X$ with marked 
points $P_{1},\dots, P_{N}$, Weng \cite{Weng} defines mutually compatible metrics on the bundles $\omega_{\pi}$, $\omega_{\pi}(D)$, and 
$\mathcal{O}(\mathscr{s}_{i})$ over $\mathcal{C}_{g,N}$. Specifically, a metric on $K_{X}(P_{1}+\cdots+P_{N})$ that is ``good'' in the sense of Mumford is 
introduced via the hyperbolic metric on $X=\Gamma\bk\HH^{*}$, while metrics on the bundles $K_{X}$ and $\mathcal{O}(P_{i})$ are introduced using the 
Arakelov metric and the Green's function of the hyperbolic metric (with singularities at the marked points) on $X$. Through rather involved arguments—in particular, 
by employing the local index theorem \eqref{LIT-2} for $n=1$—Weng demonstrates the validity of the Deligne isomorphism \eqref{D-iso} for curves with $N$ 
marked points, involving a constant $c(g)$.

In \cite{F1}, the isomorphism \eqref{TZ-isom} for the case $n=1$ with the exact constant
$$c(g,N)=(2g-2+N)\left(\frac{\zeta'(-1)}{\zeta(-1)} + \frac{1}{2}\right)$$
was proved by reduction to the compact case through successive employment of the gluing morphisms $\overline\M_{{g,N}}\times\overline\M_{1,1}\to\overline\M_{g+1,N-1}$ and 
the Deligne isomorphism \eqref{D-iso}. The Quillen metric \eqref{det-n-1} and the constant $c(g,N)$ were obtained through a subtle analysis of the Selberg zeta 
function and the small eigenvalues of the Laplace operator on degenerating Riemann surfaces.

Finally, we note that in \cite{FIM}, the isomorphism \eqref{TZ-isom} for the case $n=1$ was generalized, including the exact constant, to the case of orbifolds. 
An interesting open problem is to explicitly formulate the Deligne isomorphism for orbifolds and derive it directly from the local index 
theorem (Theorem \ref{TZ-gen}).

\vspace{2mm}
\noindent
\textbf{Note added in Proof.}  It can be shown that indeed the moduli space $\mathcal{M}_{g,N}$ does not admit non-constant pluriharmonic functions when $g\geq 3$,
so Proposition \ref{2-p} is not needed for the proof of \eqref{TZ-isom}.

\noindent
Международный математический институт
им. Л. Эйлера;\\
Stony Brook University, USA\\
{\it E-mail}: leontak@math.stonybrook.edu
\end{document}